\documentclass{amsart}
\usepackage{amsmath,amsthm,amssymb,amsfonts,latexsym}
\usepackage{amscd,amsopn,mathtools,mathrsfs,eucal}
\usepackage[all]{xy}
\SelectTips{eu}{}
\usepackage{needspace}
\usepackage{hyperref}
\newtheorem{introthm}{Theorem}[]

\newtheorem{inttcor}{Corollary}[]

\newtheorem*{intque*}{Question}
\newtheorem*{intexa*}{Example}
\newcommand{\numberseries}{\bfseries}   
\newlength{\thmtopspace}                
\newlength{\thmbotspace}                
\newlength{\thmheadspace}               
\newlength{\thmindent}                  
\newtheoremstyle{bfupright head,slanted body}
{\thmtopspace}{\thmbotspace}
{\slshape}{\thmindent}{\bfseries}{.}{\thmheadspace}
{{\numberseries \thmnumber{#2\;}}\thmnote{#3}}

\newtheoremstyle{bfupright head,upright body}
{\thmtopspace}{\thmbotspace}
{\upshape}{\thmindent}{\bfseries}{.}{\thmheadspace}
{{\numberseries \thmnumber{#2\;}}\thmnote{#3}}

\newtheoremstyle{fixed bf head,slanted body}
{\thmtopspace}{\thmbotspace}{\slshape}
{\thmindent}{\bfseries}{.}{\thmheadspace}
{{\numberseries \thmnumber{#2\;}}\thmname{#1}\thmnote{ (#3)}}

\newtheoremstyle{fixed bf head,upright body}
{\thmtopspace}{\thmbotspace}{\upshape}
{\thmindent}{\bfseries}{.}{\thmheadspace}
{{\numberseries \thmnumber{#2\;}}\thmname{#1}\thmnote{ (#3)}}

\newtheoremstyle{numbered paragraph}
{\thmtopspace}{\thmbotspace}{\upshape}
{\thmindent}{\upshape}{}{\thmheadspace}
{{\numberseries \thmnumber{#2.}}}

\theoremstyle{bfupright head,slanted body}
\newtheorem{res}{}[section]             \newtheorem*{res*}{}

\theoremstyle{bfupright head,upright body}
\newtheorem{bfhpg}[res]{}               \newtheorem*{bfhpg*}{}

\theoremstyle{fixed bf head,slanted body}
\newtheorem{thm}[res]{Theorem}          \newtheorem*{thm*}{Theorem}
\newtheorem{prp}[res]{Proposition}      \newtheorem*{prp*}{Proposition}
\newtheorem{cor}[res]{Corollary}        \newtheorem*{cor*}{Corollary}
\newtheorem{lem}[res]{Lemma}            \newtheorem*{lem*}{Lemma}
         \newtheorem*{que*}{Question}
\theoremstyle{fixed bf head,upright body}
\newtheorem{dfn}[res]{Definition}       \newtheorem*{dfn*}{Definition}
\newtheorem{rmk}[res]{Remark}           \newtheorem*{rmk*}{Remark}
           \newtheorem*{exa*}{Example}
\newtheorem{setup}[res]{Setup}           \newtheorem*{setup*}{Setup}
           \newtheorem*{nota*}{Notation}

\theoremstyle{numbered paragraph}
\newtheorem{ipg}[res]{}

\newlength{\thmlistleft}        
\newlength{\thmlistright}       
\newlength{\thmlistpartopsep}   
\newlength{\thmlisttopsep}      
\newlength{\thmlistparsep}      
\newlength{\thmlistitemsep}     

\newcounter{eqc}
	{\end{list}}%

\newcounter{prt}
\newenvironment{prt}{\begin{list}{\upshape (\alph{prt})}%
		{\usecounter{prt}%
			\setlength{\leftmargin}{\thmlistleft}%
			\setlength{\labelwidth}{\thmlistleft}%
			\setlength{\rightmargin}{\thmlistright}%
			\setlength{\partopsep}{\thmlistpartopsep}%
			\setlength{\topsep}{\thmlisttopsep}%
			\setlength{\parsep}{\thmlistparsep}%
			\setlength{\itemsep}{\thmlistitemsep}}}%
	{\end{list}}%

\newcounter{rqm}
\newenvironment{rqm}{\begin{list}{\upshape (\arabic{rqm})}%
		{\usecounter{rqm}%
			\setlength{\leftmargin}{\thmlistleft}%
			\setlength{\labelwidth}{\thmlistleft}%
			\setlength{\rightmargin}{\thmlistright}%
			\setlength{\partopsep}{\thmlistpartopsep}%
			\setlength{\topsep}{\thmlisttopsep}%
			\setlength{\parsep}{\thmlistparsep}%
			\setlength{\itemsep}{\thmlistitemsep}}}%
	{\end{list}}%

	{\end{list}}%

\newenvironment{prf*}[1][Proof]{%
	\begin{proof}[\bf #1]
		\setcounter{equation}{0}
		}
	{\end{proof}
}

\numberwithin{equation}{res}
\allowdisplaybreaks[1]
\newcommand{\kk}{\Bbbk}
\newcommand{\Q}{Q}
\newcommand{\EE}{\mathscr E}
\newcommand{\rQ}{\mathfrak r}
\newcommand{\KQ}{\mathbf{K}_{\Q}(A)}
\newcommand{\KI}{\mathbf K_{\Q}({}_A\Inj)}
\newcommand{\KAI}{\mathbf K_{\Q}^{\mathrm{ac}}({}_A\Inj)}

\newcommand{\DQ}{\mathbf D_{\Q}(A)}
\newcommand{\X}{\mathcal{X}}
\newcommand{\Y}{\mathcal{Y}}
\newcommand{\Mod}[1]{{}_{#1}\operatorname{Mod}}
\DeclareMathOperator{\Inj}{Inj}
\DeclareMathOperator{\Prj}{Prj}
\DeclareMathOperator{\Hom}{Hom}
\DeclareMathOperator{\Ext}{Ext}
\DeclareMathOperator{\Ker}{Ker}
\DeclareMathOperator{\Coker}{Cok}
\DeclareMathOperator{\Thick}{Thick}
\DeclareMathOperator{\Add}{Add}

\newcommand{\os}{\mathrm{os}}
\newcommand{\Z}{\mathbb Z}

\DeclareMathOperator{\GPrj}{GPrj}
\DeclareMathOperator{\GInj}{GInj}

\DeclareMathOperator{\pd}{pd}
\DeclareMathOperator{\id}{id}

\DeclareMathOperator{\Ho}{Ho}
\newcommand{\Fex}{\mathscr F}
\newcommand{\QFex}{{}_{\Q}\mathscr F}
\newcommand{\cA}{\mathcal A}
\newcommand{\cB}{\mathcal B}
\newcommand{\W}{\mathcal W}

\newcommand{\spx}{\mathrm{spl}}
\newcommand{\Gor}{\mathrm{Gor}}
\newcommand{\RepQ}[1]{\operatorname{Rep}_{\Q}(#1)}
\newcommand{\KP}{\mathbf K_{\Q}({}_A\Prj)}
\newcommand{\KAP}{\mathbf K_{\Q}^{\mathrm{ac}}({}_A\Prj)}

\makeatletter
\let\paper@oddhead\@oddhead
\let\paper@evenhead\@evenhead
\newcommand*\paper@widehead[1]{%
  \hss\hbox to \dimexpr\textwidth+92pt\relax{#1}\hss}
\def\@oddhead{\paper@widehead{\paper@oddhead}}
\def\@evenhead{\paper@widehead{\paper@evenhead}}
\makeatother

\title[Triangle equivalences for $Q$-shaped homotopy categories induced by balanced pairs]
{Triangle equivalences for $Q$-shaped homotopy categories induced by balanced pairs}
\author{Peiru Yang}
\address{School of Mathematics and Statistics, Northeast Normal University,
Changchun 130024, Jilin Province, P. R. China}
\email{yangprlife@163.com}
\author[Xianhui Fu]{Xianhui Fu\textsuperscript{*}}
\address{School of Mathematics and Statistics, Northeast Normal University,
Changchun 130024, Jilin Province, P. R. China}
\email{fuxianhui@gmail.com}
\thanks{\textsuperscript{*}Corresponding author.
This research was supported by NSF of China (Grant No.~12661004) and NSF of China (Grant No.~12671046).}
\date{}
\makeatletter
\@namedef{subjclassname@2020}{\textup{2020} Mathematics Subject Classification}
\makeatother
\subjclass[2020]{Primary 18G80;
Secondary 16E65, 18G25, 18N40}
\keywords{Balanced pair, $Q$-shaped homotopy category,
$Q$-shaped derived category, exact model structure, triangle equivalence}
\hypersetup{pdftitle={Triangle equivalences for $Q$-shaped homotopy categories induced by balanced pairs},
pdfauthor={Peiru Yang and Xianhui Fu},
pdfsubject={Balanced pair},
pdfkeywords={balanced pair, Q-shaped derived category, exact model structure}}
\begin{document}
\begin{abstract}
Let $A$ be an algebra over a commutative noetherian
hereditary ring $\kk$, and let $\Q$ be a small, Hom-finite,
locally bounded $\kk$-linear category with a Serre functor,
the strong retraction property, and a nilpotent pseudo-radical.
For every admissible balanced pair $(\X,\Y)$ of finite dimension
in $\Mod{A}$, we establish a triangle equivalence
$\mathbf K_{\Q}(\X)\simeq\mathbf K_{\Q}(\Y)$ between $Q$-shaped homotopy categories,
extending Chen's theorem for complexes.
If $A$ is left-Gorenstein, the equivalence for Gorenstein
projective and Gorenstein injective modules restricts to
$\KP\simeq\KI$.
This restriction is compatible with localization to the $Q$-shaped derived category $\DQ$
and yields a recollement of $\KP$ by its full subcategory
of exact objects and $\DQ$.
\end{abstract}
\maketitle
\enlargethispage{2pt}

\section{Introduction}
Let $\mathcal A$ be an abelian category, and let $\X$ and $\Y$
be full additive subcategories closed under direct summands.
Recall from \cite{Chen} that the pair $(\X,\Y)$  is called a \emph{balanced pair} in $\mathcal A$ if every
object of $\mathcal A$ admits an $\X$-resolution which is
exact after applying $\Hom_{\mathcal A}(-,Y)$ for every
$Y\in\Y$, and a $\Y$-coresolution which is exact after
applying $\Hom_{\mathcal A}(X,-)$ for every $X\in\X$.
A balanced pair is \emph{admissible} if every right
$\X$-approximation is an epimorphism, or equivalently, every
left $\Y$-approximation is a monomorphism.
Chen proved that any admissible balanced pair $(\X,\Y)$ of finite
dimension induces a triangle equivalence $\mathbf K(\X)\simeq\mathbf K(\Y)$;
see \cite[Theorem~A]{Chen}.
Let $A$ be a ring and $\Mod{A}$ be the category of left $A$-modules. We denote by ${}_A\GPrj$ and ${}_A\GInj$ the full subcategories of $\Mod{A}$ consisting of Gorenstein projective and Gorenstein injective left $A$-modules, respectively.
If $A$ is a left-Gorenstein ring, then $({}_A\GPrj,{}_A\GInj)$ is an admissible balanced pair of finite dimension. The associated triangle equivalence
$\mathbf K({}_A\GPrj)\simeq\mathbf K({}_A\GInj)$
restricts to a triangle equivalence
$\mathbf K({}_A\Prj)\simeq\mathbf K({}_A\Inj)$;
see \cite[Theorem~B]{Chen}.
When $A$ is commutative Gorenstein, this recovers the Iyengar--Krause equivalence up to natural isomorphism (\cite[Proposition~6.2]{Chen}).
Hu, Ren, Yang and You obtained these equivalences from
exact model structures on categories of complexes
\cite[Theorem~4.10 and Corollaries~4.11 and~5.5]{HRYY}.

Under Setup~\ref{setup:Q}, the $\Q$-shaped derived category $\DQ$, introduced by Holm and
J{\o}rgensen \cite{HJ22}, extends the classical derived
category from $A$-complexes to $\Q$-shaped $A$-modules.
The $\Q$-shaped homotopy category $\KQ$ was subsequently
introduced by Slaftsos and Vit\'oria \cite{SV26} as an
analogue of the homotopy category of $A$-complexes.
It is the stable category of the Frobenius exact category
$\Mod{\Q,A}$ equipped with the objectwise split exact structure. Moreover, the canonical functor
$\KQ\to\DQ$ is a Verdier localization; see
\cite[Definition~6.9, Example~6.10, and Theorem~6.11]{SV26}.
We write $\Mod{\Q,A}$ for the category of $\kk$-linear functors
from $\Q$ to $\Mod{A}$. For a full additive subcategory
$\X\subseteq\Mod{A}$ closed under direct summands, we set
\[
\RepQ{\X}
=
\{M\in\Mod{\Q,A}\mid M(q)\in\X
  \text{ for every }q\in\Q\}.
\]
Equipped with the objectwise split exact structure,
$\RepQ{\X}$ is a Frobenius exact category. Its projective-injective objects are
precisely the contractible objects taking values in $\X$;
see \cite{MY} for details on contractible objects.
The inclusion $\RepQ{\X}\hookrightarrow\Mod{\Q,A}$ induces
a triangle equivalence $
\underline{\RepQ{\X}}
\xrightarrow{\ \sim\ }
\mathbf K_{\Q}(\X),$
where $\mathbf K_{\Q}(\X)$ denotes the full subcategory of $\KQ$ whose objects are $\Bbbk$-linear functors $\Q\to \X.$

The purpose of this paper is to extend Chen's equivalence
and restriction theorems to $\Q$-shaped homotopy categories.
Our approach is to realize $\mathbf K_{\Q}(\X)$ and
$\mathbf K_{\Q}(\Y)$ as the homotopy categories of suitable
exact model structures.
Let $(\X,\Y)$ be an admissible balanced pair in $\Mod{A}$, and
let $\Fex$ denote the class of short exact sequences in $\Mod{A}$ that remain exact after applying $\Hom_A(X,-)$ for every $X\in\X$. Then we have the induced exact category $\cB=(\Mod{\Q,A},\QFex)$ on $\Mod{\Q,A}$, where $\QFex$ denotes the class of short exact sequences in $\Mod{\Q,A}$ that its evaluation at each $q\in\Q$ belongs to
$\Fex$.
If $(\X,\Y)$ has finite dimension $d$, then $\cB$ is a good
$d$-Gorenstein exact category in the sense of \cite[Definition A.1]{GS}. It admits hereditary
projective and injective exact model structures with the
same trivial objects and weak equivalences.
Their homotopy categories are triangle equivalent to
$\mathbf K_{\Q}(\X)$ and $\mathbf K_{\Q}(\Y)$, respectively.
This yields the following result.

\begin{introthm}\label{first-thm}
Let $(\X,\Y)$ be an admissible balanced pair of finite
dimension in $\Mod{A}$. Then there is a triangle equivalence
$\mathbf K_{\Q}(\X)\simeq\mathbf K_{\Q}(\Y).$
\end{introthm}

Denote by $_{A}\mathrm{Prj}$ (resp. $_{A}\mathrm{Inj}$) the full subcategory of $\Mod{A}$ consisting of  projective (resp. injective) left $A$-modules.
Our second result concerns left-Gorenstein rings.
Following \cite{Be}, a ring $A$ is left-Gorenstein if a left
$A$-module has finite projective dimension if and only if
it has finite injective dimension. The proof uses
Beligiannis's characterization of such rings.
\begin{introthm}\label{second-main thm}
Let $A$ be a left-Gorenstein ring. Then there is a triangle equivalence
$\mathbf K_{\Q}({}_A\GPrj)\simeq
\mathbf K_{\Q}({}_A\GInj)$, which restricts to a triangle equivalence $\KP\simeq\KI.$
\end{introthm}

Let $Q_P$ and $Q_I$ be the composite triangle functors
\[
\begin{aligned}
Q_P\colon\KP
&\xrightarrow{\mathrm{incl}}\KQ
\xrightarrow{q_{\mathrm{ab}}}\DQ,\\
Q_I\colon\KI
&\xrightarrow{\mathrm{incl}}\KQ
\xrightarrow{q_{\mathrm{ab}}}\DQ,
\end{aligned}
\]
where the first arrows are the canonical inclusions and
$q_{\mathrm{ab}}$ is the Verdier localization of
\cite[Theorem~6.11]{SV26}. Set
\[
\KAP=\Ker Q_P \quad\text{and}\quad
\KAI=\Ker Q_I.
\]
Thus $\KAP$ and $\KAI$ are the full thick subcategories
of $\KP$ and $\KI$, respectively, consisting of exact
$\Q$-shaped modules. Recently, Ma and Yang \cite{MY} showed that there is a recollement of triangulated categories as follows:
\[
\xymatrix@C=3.5pc{
\KAI
  \ar[r]|{i_*}
&
\KI
  \ar@<-1.6ex>[l]_{i^*}
  \ar@<1.6ex>[l]^{i^!}
  \ar[r]|{Q_I}
&
\DQ
  \ar@<-1.6ex>[l]_{L_I}
  \ar@<1.6ex>[l]^{R_I}
}.
\]
Moreover, if $A$ is left noetherian, $\KAI$ and $\KI$ are compactly generated triangulated categories \cite[Theorems~4.8 and~4.9]{MY}. Combining Theorem~\ref{second-main thm} with
Proposition~\ref{prop:localization-compatible}
yields the following consequence.

\begin{inttcor}\label{main-cor}
Let $A$ be a left-Gorenstein ring. The following statements hold.
\begin{prt}
\item The inclusion $i_{P*}\colon\KAP\hookrightarrow\KP$ and
$Q_P\colon\KP\to\DQ$ extend to a recollement of triangulated categories
\[
\xymatrix@C=3.5em{
\KAP
  \ar[r]|{i_{P*}}
&
\KP
  \ar@<-1.6ex>[l]_{i_P^*}
  \ar@<1.6ex>[l]^{i_P^!}
  \ar[r]|{Q_P}
&
\DQ
  \ar@<-1.6ex>[l]_{L_P}
  \ar@<1.6ex>[l]^{R_P}
}.
\]
In particular, $Q_P$ induces a triangle equivalence
\[
\KP/\KAP\xrightarrow{\ \sim\ }\DQ.
\]

\item If $A$ is also left noetherian, then $\KP$ and $\KAP$
are compactly generated triangulated categories.
\end{prt}
\end{inttcor}

In Section~\ref{sec:preliminaries}, we fix notation and recall
the relevant facts about $\Q$-shaped modules, balanced pairs,
and exact model structures. In Section~\ref{sec:relative-derived},
we prove Theorem~\ref{first-thm} by identifying both $\mathbf K_{\Q}(\X)$
and $\mathbf K_{\Q}(\Y)$ with the relative $\Q$-shaped derived
category associated with a balanced pair $(\X,\Y)$. In
Section~\ref{sec:restrictions-compacts}, we prove the restriction
theorem for left-Gorenstein rings (Theorem~\ref{second-main thm}) and use its
compatibility with localization to obtain the recollement of
$\KP$ in Corollary~\ref{main-cor}. We also give a sufficient condition
for $\mathbf K_{\Q}(\X)$ to be compactly generated.

\section{Preliminaries and notation}\label{sec:preliminaries}

Let $\kk$ be a commutative ring, $A$ an associative $\kk$-algebra, and
$\Q$ a small $\kk$-preadditive category. Write $\Mod{A}$ for the category
of left $A$-modules, with full subcategories ${}_A\Prj$ of projectives
and ${}_A\Inj$ of injectives.

\begin{setup}\label{setup:Q}\label{setup:standing}
Throughout this paper, $\kk$ denotes a nonzero commutative
noetherian hereditary ring and $A$ is a $\kk$-algebra.
We assume that $\Q$ satisfies the following conditions; see
\cite[Setup~2.5 and Definition~7.3]{HJ22}.
\begin{rqm}
\item\label{ass:hom-finite} \emph{Hom-finiteness:} Each hom
$\kk$-module $\Q(p,q)$ is finitely generated and projective.
\item\label{ass:locally-bounded} \emph{Local boundedness:}
For every $q\in \Q$, the sets
\[
N_-(q)=\{p\in \Q\mid \Q(p,q)\ne0\}\quad\text{and}\quad
N_+(q)=\{p\in \Q\mid \Q(q,p)\ne0\}
\]
are finite.
\item\label{ass:serre} \emph{Existence of a Serre functor:}
There is a $\kk$-linear auto-equivalence $\mathbb S:\Q\to \Q$
and natural isomorphisms
\[
\Q(p,q)\cong\Hom_{\kk}(\Q(q,\mathbb S(p)),\kk).
\]
\item\label{ass:retraction} \emph{Strong retraction property:}
For each $q\in \Q$, the unit map $\kk\to \Q(q,q)$,
$\lambda\mapsto\lambda \mathrm{id}_q$, admits a $\kk$-linear retraction.
The retractions can be chosen so that the decompositions
\[
\Q(q,q)=(\kk\cdot \mathrm{id}_q)\oplus\mathfrak r_q
\]
satisfy
\[
\mathfrak r_q\circ\mathfrak r_q\subseteq\mathfrak r_q
\quad\text{and}\quad
\Q(q,p)\circ \Q(p,q)\subseteq\mathfrak r_p\quad(p\ne q).
\]
These submodules define the \emph{pseudo-radical ideal} $\rQ$ by
\[
\rQ(q,q)=\rQ_q \quad\text{and}\quad \rQ(p,q)=\Q(p,q)\quad(p\ne q);
\]
see \cite[Lemma~7.7]{HJ22}.
\item\label{ass:nilpotence} \emph{Nilpotence:} There is an
integer $N\ge1$ such that $\rQ^N=0$.
\end{rqm}
\end{setup}

\begin{bfhpg}[The category of $\Q$-shaped modules]
\label{par:Q-modules}
We write $\Mod{\Q,A}$ for the category whose objects are
$\kk$-linear functors from $\Q$ to $\Mod{A}$ and whose morphisms
are natural transformations. Its objects are called
\emph{$\Q$-shaped $A$-modules}.
When $A=\kk$, we write $\Mod{\Q}$ instead of
$\Mod{\Q,\kk}$.
For a full additive subcategory $\mathcal X\subseteq\Mod{A}$, set
\[
\RepQ{\mathcal X}
=\{M\in\Mod{\Q,A}\mid M(q)\in\mathcal X\text{ for every }q\in \Q\},
\]
which is a full subcategory of $\Mod{\Q,A}$ whose objects are $\Bbbk$-linear functors $\Q\to \mathcal X$.

\begin{ipg}\label{adjoint triple}
 Recall from \cite[Corollary 3.9]{HJ22} that for every object $q$ in $\Q$ there is an adjoint triple $(F_{q},E_{q},G_{q})$ as follows:
  \begin{equation*}
  \xymatrix@C=4pc{
    \Mod{\Q,A}
    \ar[r]^-{E_{q}}
    &
    \Mod{A}
    \ar@/_1.8pc/[l]_-{F_{q}}
    \ar@/^1.8pc/[l]^-{G_{q}}
  }
  \qquad \text{given by} \qquad
  {\setlength\arraycolsep{1.5pt}
   \renewcommand{\arraystretch}{1.2}
  \begin{array}{rcl}
  F_q(M) &=& \Q(q,-) \otimes_\kk M \\
  E_q(X) &=& X\mspace{1.5mu}(q) \\
  G_{q}(M) &=& \Hom_{\kk}(\Q(-, q),M)\;
  \end{array}
  }
  \end{equation*}
for $M\in \Mod{A}$ and $X\in \Mod{\Q,A}$.
Here $E_q$ is evaluation at $q$, and all three functors are exact
\cite[Corollary~3.9]{HJ22}.
\end{ipg}

\begin{ipg}
Following \cite[Definition~7.9]{HJ22}, the left and right stalks
at $q\in\Q$ are
\[
 S\langle q\rangle=\Q(q,-)/\rQ(q,-)\in\Mod{\Q}
 \qquad\text{and}\qquad S\{q\}=\Q(-,q)/\rQ(-,q)\in\operatorname{Mod}_{\Q}.
\]
By \cite[Proposition~7.15]{HJ22}, for every $q\in\Q$ there is an adjoint triple $(C_q,S_q,K_q)$ as follows:
  \begin{equation*}
  \xymatrix@C=4pc{
    \Mod{A}
    \ar[r]^-{S_{q}}
    &
    \Mod{\Q,A}
    \ar@/_1.8pc/[l]_-{C_{q}}
    \ar@/^1.8pc/[l]^-{K_{q}}
  }
  \qquad \text{given by} \qquad
  {\setlength\arraycolsep{1.5pt}
   \renewcommand{\arraystretch}{1.2}
  \begin{array}{rcl}
  C_q(X) &=& S\{q\} \otimes_\Q X \\
  S_q(M) &=& S\langle q\rangle\otimes_\kk M \\
  K_{q}(X) &=& \Hom_{\Q}(S\langle q\rangle,X)\;
  \end{array}
  }
  \end{equation*}
for $M\in \Mod{A}$ and $X\in \Mod{\Q,A}$.
In particular, the stalk functor $S_q$ is exact.
\end{ipg}
\end{bfhpg}

\begin{bfhpg}[Exact categories]
An \emph{exact category} is a pair $(\mathcal A,\mathcal E)$
where $\mathcal A$ is an additive category and $\mathcal E$
is a class of kernel--cokernel pairs
$(i,p)\colon A' \overset{i}{\rightarrowtail} A
\overset{p}{\twoheadrightarrow} A''$
in $\mathcal A$, called conflations, satisfying
the standard axioms. The morphism $i$ is an
\emph{inflation}, and $p$ is a
\emph{deflation}.
The exact category $(\mathcal A,\mathcal E)$ is weakly
idempotent complete if every split monomorphism admits a cokernel and every split epimorphism admits a kernel (see \cite{Buhler} for further details).
An object $P$ is \emph{projective} if
$\Hom_{\mathcal A}(P,-)$ takes conflations to short exact
sequences; \emph{injective} objects are defined dually.
We write $\Prj(\mathcal A)$ and $\Inj(\mathcal A)$ for the
full subcategories of projective and injective objects of
$(\mathcal A,\mathcal E)$. For $i\ge1$, we write $\Ext^i_{\mathcal E}$ for the
Yoneda extension groups of this exact structure.
We say that $\mathcal A$ has \emph{enough projectives} if, for each
object $X$ of $\mathcal A$, there is a deflation $P \to X$ with
$P \in \Prj(\mathcal A)$. Dually, $\mathcal A$ has \emph{enough
injectives} if each object $X$ admits an inflation $X \to I$ with
$I \in \Inj(\mathcal A)$.
For $M\in\mathcal A$, we denote its projective and injective
dimensions with respect to $\mathcal E$ by $\pd_{\mathcal E}M$
and $\id_{\mathcal E}M$, respectively. A complex $D^\bullet$ is \emph{acyclic in
$(\mathcal A, \mathcal E)$} if its differentials factor as
$d^i=\iota^{i+1}\pi^i$ through conflations
\[
0\longrightarrow Z^i\xrightarrow{\iota^i}D^i
\xrightarrow{\pi^i}Z^{i+1}\longrightarrow0
\quad(i\in\Z).
\]
The objects $Z^i$ are its cycle objects.
An additive functor between exact categories is \emph{exact}
if it preserves conflations. An exact category is \emph{Frobenius}
if it has enough projectives and injectives, and its projective
objects coincide with its injective objects.
For a Frobenius exact category $(\mathcal A,\mathcal E)$, we denote
its stable category by $\underline{\mathcal A}$. It has the same
objects as $\mathcal A$, and its morphisms are taken modulo those
factoring through a projective-injective object.
On an abelian category, the \emph{abelian exact
structure} consists of all short exact sequences, whereas
the \emph{split exact structure} consists of the split short
exact sequences.
\end{bfhpg}

\begin{bfhpg}[Cotorsion pairs and exact model structures]
We recall the terminology for the model structures used below.
All extension groups are computed in the specified exact
category.
\end{bfhpg}

\begin{dfn}\label{def:cotorsion-pairs}
Let $\mathcal D$ be an exact category. For classes of objects
$\mathcal U,\mathcal V\subseteq\mathcal D$, write
\[
\begin{aligned}
{}^\perp\mathcal V
 &=\{M\in\mathcal D\mid\Ext^1_{\mathcal D}(M,V)=0
       \text{ for all }V\in\mathcal V\},\\
\mathcal U^\perp
 &=\{N\in\mathcal D\mid\Ext^1_{\mathcal D}(U,N)=0
       \text{ for all }U\in\mathcal U\}.
\end{aligned}
\]
A pair $(\mathcal U,\mathcal V)$ is a \emph{cotorsion pair} in $\mathcal D$
if $\mathcal U={}^\perp\mathcal V$ and
$\mathcal V=\mathcal U^\perp$.
It is \emph{complete} if every $M\in\mathcal D$ admits
conflations
\[
\begin{gathered}
0\to V_M\to U_M\to M
\to0\quad\text{and}\quad
0\to M\to V^M\to U^M
\to0,
\end{gathered}
\]
with $U_M,U^M\in\mathcal U$ and $V_M,V^M\in\mathcal V$.
The morphisms $U_M\to M$ and $M\to V^M$ are called a
\emph{special $\mathcal U$-precover} and a
\emph{special $\mathcal V$-preenvelope}, respectively.
It is \emph{hereditary} if
$\Ext^i_{\mathcal D}(U,V)=0$ for all $i\ge1$,
$U\in\mathcal U$, and $V\in\mathcal V$.
\end{dfn}

A full subcategory of $\mathcal D$ is \emph{thick} if it is
closed under direct summands and satisfies the two-out-of-three
property for conflations. On a weakly idempotent complete
exact category, exact model structures correspond to Hovey
triples \cite[Corollary~3.4]{Gillespie}. A \emph{Hovey triple}
$(\mathcal C,\mathcal W,\mathcal I)$ consists of a thick class
$\mathcal W$ and two complete cotorsion pairs
$(\mathcal C,\mathcal W\cap\mathcal I)$ and
$(\mathcal C\cap\mathcal W,\mathcal I).$
The classes $\mathcal C$, $\mathcal W$, and $\mathcal I$
are, respectively, the cofibrant objects, the trivial objects and the fibrant objects. Cofibrations
are inflations with cokernel in $\mathcal C$, and fibrations
are deflations with kernel in $\mathcal I$. The model
structure is \emph{hereditary} if both cotorsion pairs are
hereditary. It is \emph{projective} if every object is fibrant,
and \emph{injective} if every object is cofibrant. Its
homotopy category is the localization at the weak equivalences.

\begin{bfhpg}[The $\Q$-shaped derived category]\label{par:Q-derived}
Following \cite[Definition~4.1]{HJ22}, one has
\[
\EE
=
\bigl\{
X\in\Mod{\Q,A}
\mid
X^{\natural}\text{ has finite projective dimension in }\Mod{\Q}
\bigr\},
\]
where $(-)^{\natural}$ is the forgetful functor from $\Mod{\Q,A}$ to $\Mod{\Q}$. Objects of $\EE$
are called \emph{exact}, and by the proof of \cite[Theorem~D]{HJ24}, $X\in\EE$ if and only if
$\Ext^1_{\Q,A}(S_q(A),X)=0$ for every $q\in\Q$.
Following \cite[Theorems~4.4 and~6.1]{HJ22}, the class $\EE$ is thick
and the hereditary Hovey triples
\[
\bigl({}^{\perp}\EE,\EE,\Mod{\Q,A}\bigr)
\qquad\text{and}\qquad
\bigl(\Mod{\Q,A},\EE,\EE^{\perp}\bigr)
\]
define the projective and injective abelian model structures,
respectively. These model structures have the same weak
equivalences \cite[Proposition~6.3]{HJ22}, and their common homotopy
category is called the \emph{$\Q$-shaped derived category of $A$},
denoted by $\DQ$.
\end{bfhpg}

\begin{bfhpg}[The $\Q$-shaped homotopy category]
Following \cite{SV26, MY}, write
\[
\Mod{\Q,A}_{\os}=(\Mod{\Q,A},{}_\Q\mathscr F_{\spx}),
\]
where ${}_\Q\mathscr F_{\spx}$ denotes the class of short exact sequences in $\Mod{\Q,A}$
\[
 0\longrightarrow X'\xrightarrow{u}X
 \xrightarrow{v}X''\longrightarrow0
\]
for which the evaluated sequence
\[
 0\longrightarrow X'(q)\xrightarrow{u(q)}X(q)
 \xrightarrow{v(q)}X''(q)\longrightarrow0
\]
splits in $\Mod{A}$ for every $q\in\Q$.
The category $\Mod{\Q,A}_{\os}$ is Frobenius.
Its projective-injective objects are called
\emph{contractible objects}; see \cite[Proposition~3.1]{MY}.
The stable category is the \emph{$\Q$-shaped homotopy category}
$\KQ$ introduced in \cite{SV26}.
\end{bfhpg}

\begin{bfhpg}[Balanced pairs]
Throughout this discussion, subcategories of $\Mod{A}$
are assumed to be full and additive and closed under
isomorphisms and direct summands.
We first recall the notions of approximation and relative resolution,
and then give the definitions of balanced pairs.
\end{bfhpg}

\begin{dfn}[{\cite{AS80}}]\label{def:approximations}
Let $\X$ and $\Y$ be subcategories of $\Mod{A}$.
A morphism $\varepsilon:X_0\to M$ is a
\emph{right $\X$-approximation} of $M$ if $X_0\in\X$ and every
morphism $X\to M$ with $X\in\X$ factors through $\varepsilon$.
Equivalently,
\[
\Hom_A(X,X_0)\xrightarrow{\Hom_A(X,\varepsilon)}
\Hom_A(X,M)\longrightarrow0
\]
is exact for every $X\in\X$.
The subcategory $\X$ is \emph{contravariantly finite} if every
$A$-module has a right $\X$-approximation.
Dually, a morphism $\eta:N\to Y^0$ is a
\emph{left $\Y$-approximation} of $N$ if $Y^0\in\Y$ and
\[
\Hom_A(Y^0,Y)\xrightarrow{\Hom_A(\eta,Y)}
\Hom_A(N,Y)\longrightarrow0
\]
is exact for every $Y\in\Y$.
Equivalently, every morphism from $N$ to an object of $\Y$
factors through $\eta$. The subcategory $\Y$ is
\emph{covariantly finite} if every $A$-module has a left
$\Y$-approximation.
\end{dfn}

Recall that a complex $Z^\bullet$ of $A$-modules is \emph{right $\X$-acyclic}
if $\Hom_A(X,Z^\bullet)$ is acyclic for every $X\in\X$.
It is \emph{left $\Y$-acyclic} if $\Hom_A(Z^\bullet,Y)$ is
acyclic for every $Y\in\Y$.
Suppose that $\X$ is contravariantly finite. An \emph{$\X$-resolution} of $M$ is a right $\X$-acyclic complex
\[
\cdots \longrightarrow X^{-2} \xrightarrow{d^{-2}} X^{-1}
\xrightarrow{d^{-1}} X^0 \xrightarrow{\varepsilon} M
\longrightarrow 0
\]
with $X^i \in \X$ for all $i \leq 0$. Equivalently, $\varepsilon$ is a right $\X$-approximation and
the induced morphisms $X^{-n}\to\Ker d^{-n+1}$ are right
$\X$-approximations for $n\ge1$, where $d^0=\varepsilon$.
We sometimes write the $\X$-resolution as
$X^\bullet\xrightarrow{\varepsilon}M$,
where $X^\bullet$ is the deleted resolution.
If $\Y$ is covariantly finite, a \emph{$\Y$-coresolution} of
$N$ is a left $\Y$-acyclic complex
\[
0\longrightarrow N\xrightarrow{\eta}Y^0
\xrightarrow{d^0}Y^1\xrightarrow{d^1}Y^2\longrightarrow\cdots
\]
with $Y^i\in\Y$ for all $i\ge0$.
Its deleted complex is denoted by
$Y^\bullet$, and the coresolution is written
$N\xrightarrow{\eta}Y^\bullet$.

\begin{dfn}[{\cite{Chen}}]
\label{def:relative-dimensions}
For a contravariantly finite subcategory $\X$, define
\[
\X\text{-}\mathrm{res.dim}\,M
=\inf\left\{n\ge0\ \middle|\
\begin{array}{l}
0\to X^{-n}\to\cdots\to X^0\to M\to0\\
\text{is an $\X$-resolution}
\end{array}\right\}.
\]
For a covariantly finite subcategory $\Y$, define
\[
\Y\text{-}\mathrm{cores.dim}\,N
=\inf\left\{n\ge0\ \middle|\
\begin{array}{l}
0\to N\to Y^0\to\cdots\to Y^n\to0\\
\text{is a $\Y$-coresolution}
\end{array}\right\}.
\]
We use the convention $\inf\varnothing=\infty$. The corresponding
global dimensions are
\[
\begin{aligned}
\X\text{-}\mathrm{res.dim}\,\Mod{A}
&=\sup_{M\in\Mod{A}}\X\text{-}\mathrm{res.dim}\,M,\\
\Y\text{-}\mathrm{cores.dim}\,\Mod{A}
&=\sup_{N\in\Mod{A}}\Y\text{-}\mathrm{cores.dim}\,N.
\end{aligned}
\]
\end{dfn}

\begin{dfn}[{\cite[Definition~1.1]{Chen}}]\label{def:balanced-pair}
A pair $(\X,\Y)$ of additive subcategories of $\Mod{A}$ is a
\emph{balanced pair} if the following conditions hold.
\begin{enumerate}
\item[\textup{(BP0)}] The subcategory $\X$ is contravariantly finite and $\Y$
is covariantly finite.
\item[\textup{(BP1)}] For each $M\in\Mod{A}$, there is an $\X$-resolution
$X^\bullet\to M$ which is left $\Y$-acyclic.
\item[\textup{(BP2)}] For each $N\in\Mod{A}$, there is a $\Y$-coresolution
$N\to Y^\bullet$ which is right $\X$-acyclic.
\end{enumerate}
\end{dfn}

Recall from \cite{Chen} that
a contravariantly finite subcategory $\X$ is \emph{admissible}
if every right $\X$-approximation is an epimorphism.
A covariantly finite subcategory $\Y$ is \emph{coadmissible}
if every left $\Y$-approximation is a monomorphism.
A balanced pair $(\X,\Y)$ is \emph{admissible} if $\X$ is
admissible, or equivalently if $\Y$ is coadmissible.

The next lemma collects the properties of balanced pairs
used below; see \cite[Proposition~2.2,
Corollaries~2.3 and~2.5]{Chen}.

\begin{lem}\label{lem:balanced-properties}
Let $(\X,\Y)$ be a balanced pair in $\Mod{A}$. Then the following statements hold.
\begin{prt}
\item The right $\X$-acyclic complexes are precisely the left
$\Y$-acyclic complexes. In particular, every $\X$-resolution
is left $\Y$-acyclic and every $\Y$-coresolution is right
$\X$-acyclic.
\item The subcategory $\X$ is admissible if and only if $\Y$
is coadmissible. In this case every $\X$-resolution and every
$\Y$-coresolution is exact in $\Mod{A}$.
\item If $(\X,\Y)$ is admissible, then $
\X\text{-}\mathrm{res.dim}\,\Mod{A}
=\Y\text{-}\mathrm{cores.dim}\,\Mod{A}.$
\end{prt}
\end{lem}

The \emph{dimension} of an admissible balanced pair is the common
value in Lemma~\ref{lem:balanced-properties}\textup{(c)}. The pair is \emph{of finite dimension} if this value is
finite. Finiteness is assumed only where explicitly stated.

\begin{bfhpg}[Exact categories induced by balanced pairs]\label{par:exact-categories}
Fix an admissible balanced pair $(\X,\Y)$ in $\Mod{A}$. Let $\Fex$ consist
of the short exact sequences $\sigma$ in $\Mod{A}$ for which
$\Hom_A(X,\sigma)$ is exact for every $X\in\X$.
By Lemma~\ref{lem:balanced-properties}, these are also the
short exact sequences for which $\Hom_A(\sigma,Y)$ is exact
for every $Y\in\Y$. Thus
\[
\begin{aligned}
\sigma\in\Fex
&\Longleftrightarrow
\Hom_A(X,\sigma)\text{ is exact for every }X\in\X\\
&\Longleftrightarrow
\Hom_A(\sigma,Y)\text{ is exact for every }Y\in\Y.
\end{aligned}
\]

The associated exact structure has the following properties;
see
\cite[Theorem~2.2]{WLH} and
\cite[Definition~4.15 and Lemma~4.16]{SV26}. The dimension
identities follow from the resolution properties in
\cite[Proposition~2.2]{Chen}.
\end{bfhpg}

\begin{lem}\label{lem:coefficient-exact}
Let $(\X,\Y)$ be an admissible balanced pair in $\Mod{A}$.
The exact category $\cA=(\Mod{A},\Fex)$ has enough projectives
and enough injectives with $
\Prj(\cA)=\X$ and $\Inj(\cA)=\Y.$
For every $M\in\Mod{A}$, one has
\[
\pd_{\Fex}M=\X\text{-}\mathrm{res.dim}\,M
\quad\text{and}\quad
\id_{\Fex}M=\Y\text{-}\mathrm{cores.dim}\,M.
\]
In particular, ${}_A\Prj\subseteq\X$ and ${}_A\Inj\subseteq\Y$.
\end{lem}

Following \cite[Definition~4.15]{SV26}, we equip $\Mod{\Q,A}$ with the exact structure $\QFex$ consisting of the short exact sequences whose evaluation at each $q\in\Q$ belongs to $\Fex$, and write $\cB=(\Mod{\Q,A},\QFex)$.
The subscripts $\Fex$ and $\QFex$ on $\Ext$, $\pd$,
and $\id$ indicate the exact structures used to compute
these invariants. We reserve $\Ext_{\Q,A}$ for extension
groups in the abelian category $\Mod{\Q,A}$.
The next lemma follows from \cite[Lemmas~4.3 and~4.4,
Remark~4.5, and Proposition~4.6]{SV26}.

\begin{lem}\label{lem:exactness}
Let $(\X,\Y)$ be an admissible balanced pair in $\Mod{A}$. The following statements hold.
\begin{prt}
\item The exact categories $(\Mod{A},\Fex)$ and $(\Mod{\Q,A},\QFex)$ have exact products
and coproducts.
\item For every $q\in \Q$, the adjoint triple $(F_q,E_q,G_q)$
consists of exact functors between $(\Mod{A},\Fex)$ and $(\Mod{\Q,A},\QFex)$.
\item The category $\cB$ has enough projectives and injectives.
Its projective objects are precisely the direct summands
of objects $\bigoplus_{q\in\Q}F_q(X_q)$ with $X_q\in\X$, and
its injective objects are precisely the direct summands
of objects $\prod_{q\in\Q}G_q(Y_q)$ with $Y_q\in\Y$.
\end{prt}
\end{lem}

\section{Q-shaped homotopy categories and triangle equivalences}\label{sec:relative-derived}

{\bf Throughout this paper}, $(\X,\Y)$ is an admissible balanced pair in $\Mod{A}$ of finite dimension $d$. We retain the notation $\cA=(\Mod{A},\Fex)$ and
$\cB=(\Mod{\Q,A},\QFex)$. We first prove that $\cB$ is a good
Gorenstein exact category. We then apply the results of
\cite[Appendix~A]{GS} to construct the corresponding exact model
structures on $\cB$.

\begin{dfn}[{\cite[Definition A.1]{GS}}]
Let $\mathcal D$ be an exact category and $n\geq 0$ be a
non-negative integer. We say that $\mathcal D$ is
\emph{$n$-Gorenstein} if
\begin{enumerate}
\item[(1)]
it has enough projective objects and enough injective objects, and
\item[(2)]
all projective objects have injective dimension at most $n$
and all injective objects have projective dimension at most $n$.
\end{enumerate}
We say that $\mathcal D$ is Gorenstein if it is $n$-Gorenstein
for some $n\geq 0$.
\end{dfn}

We set
\[
\operatorname{LP}(\mathcal D)
=
\left\{
X\in\mathcal D
\;\middle|\;
\operatorname{Ext}_{\mathcal D}^{j}
\bigl(X,\operatorname{Proj}(\mathcal D)\bigr)=0
\text{ for all } j>0
\right\}
\]
and
\[
\operatorname{RI}(\mathcal D)
=
\left\{
X\in\mathcal D
\;\middle|\;
\operatorname{Ext}_{\mathcal D}^{j}
\bigl(\operatorname{Inj}(\mathcal D),X\bigr)=0
\text{ for all } j>0
\right\}.
\]

\begin{dfn}[{\cite[Definition A.5]{GS}}] \label{good}
We call a Gorenstein exact category $\mathcal D$ \emph{good}
if it satisfies the following two conditions:
\begin{enumerate}
\item[(1)] For each $G\in\operatorname{LP}(\mathcal D)$,
there exists a conflation
\[
0\longrightarrow G\longrightarrow P\longrightarrow G'
\longrightarrow 0
\]
in $\mathcal D$ with $P\in\operatorname{Proj}(\mathcal D)$
and $G'\in\operatorname{LP}(\mathcal D)$;

\item[(2)] For each $H\in\operatorname{RI}(\mathcal D)$,
there exists a conflation
\[
0\longrightarrow H'\longrightarrow E\longrightarrow H
\longrightarrow 0
\]
in $\mathcal D$ with $E\in\operatorname{Inj}(\mathcal D)$
and $H'\in\operatorname{RI}(\mathcal D)$.
\end{enumerate}
\end{dfn}

\begin{dfn}[{\cite[Definition 2.4]{SV26}}]\label{def:Gorenstein-objects}
Let $\mathcal D$ be an exact category with enough
projectives and injectives.
A complex $P^\bullet$ of projectives is \emph{totally acyclic}
if it is acyclic in $\mathcal D$ and
$\Hom_{\mathcal D}(P^\bullet,P)$ is acyclic for every
$P\in\Prj(\mathcal D)$. An object is \emph{Gorenstein projective} if it occurs as
a cycle of such a complex. A totally acyclic complex of
projectives with specified zeroth cycle $G$ is a
\emph{complete projective resolution} of $G$. Gorenstein
injective objects and complete injective resolutions are
defined dually. Their classes are denoted by
$\GPrj(\mathcal D)$ and $\GInj(\mathcal D)$.
\end{dfn}

By Lemma~\ref{lem:coefficient-exact}, we have
\begin{equation}\label{eq:finite-base}
\sup_{M\in\Mod{A}}\pd_{\Fex}M
=\sup_{M\in\Mod{A}}\id_{\Fex}M=d<\infty.
\end{equation}
The model structures below follow from the Gorenstein
criterion in \cite[Example~A.14]{GS}.

\begin{prp}\label{prop:finite-model}
Let $(\X,\Y)$ be an admissible balanced
pair in $\Mod{A}$ of finite dimension $d$. Then the exact category $\cB=(\Mod{\Q,A},\QFex)$ is a good $d$-Gorenstein exact category with
\[
\GPrj(\cB)=\RepQ{\X}\quad \text{and}\quad
\GInj(\cB)=\RepQ{\Y}.
\]
 Consequenlty, there are hereditary exact model structures on $\cB$
with Hovey triples
\begin{equation*}
(\RepQ{\X},\W,\Mod{\Q,A})
\quad\text{and}\quad
(\Mod{\Q,A},\W,\RepQ{\Y}),
\end{equation*}
where
\[
\begin{aligned}
\W
&=\{M\in\cB\mid\pd_{\QFex}M<\infty\}
 =\{M\in\cB\mid\id_{\QFex}M<\infty\}.
\end{aligned}
\]
These model structures have the same weak equivalences.
\end{prp}
\begin{proof}
By Lemma~\ref{lem:exactness}, the category $\cB$ has enough
projectives and enough injectives. For families $(X_q)_{q\in\Q}$ in $\X$ and $(Y_q)_{q\in\Q}$ in $\Y$,
there are natural isomorphisms
\[
\begin{aligned}
\bigoplus_{q\in\Q}F_q(X_q)\cong\prod_{q\in\Q}G_{\mathbb S(q)}(X_q)\quad \text{and}\quad
\prod_{q\in\Q}G_q(Y_q)
&\cong\bigoplus_{q\in\Q}F_{\mathbb S^{-1}(q)}(Y_q);
\end{aligned}
\]
see \cite[Lemma~3.4 and Proposition~3.7]{HJ24}.
By \eqref{eq:finite-base}, for each $q\in\Q$ we may choose
an injective resolution in $\cA$
\[
0\longrightarrow X_q\longrightarrow I_q^0
\longrightarrow\cdots\longrightarrow I_q^d
\longrightarrow0
\]
with each $I_q^j\in\Y.$
Since each $G_{\mathbb S(q)}$ is exact and preserves injectives,
and products in $\cB$ are exact, the induced sequence
\[
0\longrightarrow\bigoplus_{q\in\Q}F_q(X_q)
\longrightarrow\prod_{q\in\Q}G_{\mathbb S(q)}(I_q^0)
\longrightarrow\cdots
\longrightarrow\prod_{q\in\Q}G_{\mathbb S(q)}(I_q^d)
\longrightarrow0
\]
is an injective resolution in $\cB$. Consequently, $\id_{\QFex}\!\left(\bigoplus_{q\in\Q}F_q(X_q)\right)\leq d.$
By Lemma~\ref{lem:exactness}, every projective object of $\cB$
is a direct summand of such a coproduct. Hence $
\id_{\QFex}P\leq d$ for every $P\in\Prj(\cB)$.
Dually, the functors $F_{\mathbb S^{-1}(q)}$ are exact and
preserve projectives. Applying them to projective resolutions
of the $Y_q$ of length at most $d$ and using the exactness
of coproducts in $\cB$, we obtain
\[
\pd_{\QFex}\!\left(\prod_qG_q(Y_q)\right)
=
\pd_{\QFex}\!\left(\bigoplus_qF_{\mathbb S^{-1}(q)}(Y_q)\right)
\leq d.
\]
By Lemma~\ref{lem:exactness}, every injective object of $\cB$
is a direct summand of such a product. Hence $
\pd_{\QFex}I\leq d$ for every $I\in\Inj(\cB).$
Thus $\cB$ is a $d$-Gorenstein exact category. Moreover, $\cB$ is idempotent
complete because its underlying category is abelian.

Since $(\X,\Y)$ is an admissible balanced pair in $\Mod{A}$ of finite dimension $d$, it follows from  Lemma~\ref{lem:coefficient-exact} that
$$\sup_{M\in\Mod{A}}\pd_{\Fex}M=\sup_{M\in\Mod{A}}\id_{\Fex}M=d<\infty
,$$ and then
\[
\GPrj(\cA)=\Prj(\cA)=\X
\quad \text{and} \quad
\GInj(\cA)=\Inj(\cA)=\Y.
\]
By \cite[Theorems~4.11 and~4.13]{SV26}, one has
\[
\GPrj(\cB)=\RepQ{\X}
\quad \text{and}\quad
\GInj(\cB)=\RepQ{\Y}.
\]

Now we verify that $\cB$ is good in the sense of
\cite[Definition~A.5]{GS}. Let $G$ satisfy
$\Ext^i_{\QFex}(G,P)=0$ for every $P\in\Prj(\cB)$ and all
$i>0$. We mention that $G_q\cong F_{\mathbb S^{-1}(q)}$ is exact and preserves
projectives. Hence, for every $N\in\cA$,
\[
\pd_{\QFex}G_q(N)\leq\pd_{\Fex}N\leq d.
\]
Since $\cB$ is a Gorenstein exact category, it follows from \cite[Lemma~A.8]{GS} that
\[
\Ext^1_{\Fex}(G(q),N)
\cong \Ext^1_{\QFex}(G,G_q(N))=0
\]
for any $N\in\cA.$
Thus $G(q)\in\Prj(\cA)$ for every $q\in\Q$. By
\cite[Theorem~4.11]{SV26}, $G\in \GPrj(\cB).$  Conversely, every cycle in a complete projective resolution satisfies the above Ext-vanishing condition by
\cite[Lemma 2.6]{SV26}. Thus $$\GPrj(\cB)=\{G\in \Mod{Q,A} \mid \Ext^i_{\QFex}(G,P)=0~\text{for all}~P\in \Prj(\cB),~i\geq 1\}.$$
The dual argument, using
\cite[Theorem~4.13]{SV26}, gives the corresponding identification
$$\GInj(\cB)=\{G\in \Mod{Q,A} \mid \Ext^i_{\QFex}(I,G)=0~\text{for all}~I\in \Inj(\cB),~i\geq 1\}.$$
By Definition \ref{good}, $\cB$ is a good Gorenstein exact category.

Since $\cB$ is idempotent complete, it follows from
\cite[Example~A.14]{GS} that there are hereditary exact model structures on $\cB$
with Hovey triples
\begin{equation*}
(\RepQ{\X},\W,\Mod{\Q,A})
\quad\text{and}\quad
(\Mod{\Q,A},\W,\RepQ{\Y}).
\end{equation*}
These model structures have the same weak equivalences.
Here the asserted descriptions of $\W$ and its thickness follow
from \cite[Lemma~A.2 and Remark~A.4]{GS}.
\end{proof}

To characterize the trivial objects in Proposition \ref{prop:finite-model}, consider the following classes:
\begin{align*}
\W(\X)&=\{M\in\Mod{\Q,A} \mid
  \Ext^1_{\QFex}(S_q(X),M)=0\text{ for all }q\in \Q,\ X\in\X\},
  \\
\W(\Y)&=\{M\in\Mod{\Q,A}\mid
  \Ext^1_{\QFex}(M,S_q(Y))=0\text{ for all }q\in \Q,\ Y\in\Y\}.
\end{align*}
We will show that both classes coincide with $\W$.

\begin{lem}\label{lem:stalk-thick}
Let $(\X,\Y)$ be an admissible balanced
pair in $\Mod{A}$ of finite dimension. The following statements hold for all $i\geq 1$ and $q\in\Q$.
\begin{prt}
\item The class $\W(\X)$ is thick and $\Ext^i_{\QFex}(S_q(X),M)=0$
for all $X\in\X$ and $M\in\W(\X)$.
\item The class $\W(\Y)$ is thick and $\Ext^i_{\QFex}(M,S_q(Y))=0$
for all $Y\in\Y$ and $M\in\W(\Y)$.
\end{prt}
\end{lem}

\begin{proof}
The statement (a) follow from
\cite[Lemma~5.1 and Proposition~3.3]{SV26}, and
the statement (b) for $\W(\Y)$ follow from
\cite[Lemma~5.5]{SV26} and the dual of
\cite[Proposition~3.3]{SV26}.
\end{proof}

\begin{lem}\label{lem:K-exact}
Let $0\to U\to V\to Z\to0$ be a conflation in $\cB$
with $U\in\W(\X)$. For every $q\in \Q$, the sequence
\[
0\longrightarrow K_q(U)\longrightarrow K_q(V)
\longrightarrow K_q(Z)\longrightarrow0
\]
is a conflation in $\cA$.
\end{lem}
\begin{proof}
Fix $q\in\Q$ and for each $X\in\X$, we have
$\Ext^1_{\QFex}(S_q(X),U)=0$.
Applying $\Hom_{\Q,A}(S_q(X),-)$ to the given conflation
and using the adjunction $(S_q,K_q)$ gives an exact sequence
\[
0\to\Hom_A(X,K_q(U))\to\Hom_A(X,K_q(V))\to\Hom_A(X,K_q(Z))\to0.
\]
Since $_{A}\mathrm{Prj}\subseteq\X$ by Lemma \ref{lem:coefficient-exact}, we can take $X=A$. It follows that the sequence
\[
0 \longrightarrow K_q(U) \longrightarrow K_q(V)
  \longrightarrow K_q(Z) \longrightarrow 0
\]
is exact in $\Mod{A}$. Since it remains exact after applying
$\Hom_A(X,-)$ for every $X \in \X$, it is a conflation in $\cA$
by the definition of $\Fex$.
\end{proof}

\begin{lem}\label{lem:injective-recognition}
Let $(\X,\Y)$ be an admissible balanced pair in $\Mod{A}$ of finite dimension $d$. Then we have
\[
\RepQ{\Y}\cap\W(\X)=\Inj(\cB)
\quad\text{and}\quad
\RepQ{\X}\cap\W(\Y)=\Prj(\cB).
\]
\end{lem}
\begin{proof}
The inclusions from right to left follow from
Lemma~\ref{lem:exactness} and the definitions of
$\W(\X)$ and $\W(\Y)$.
We prove the first equality; the second follows by duality.

Let $H\in\RepQ{\Y}\cap\W(\X)$.
By Proposition~\ref{prop:finite-model}, $H$ is Gorenstein
injective in $\cB$. Choose a complete injective resolution of $H$.
Let $H_n$ denote its cycle objects and $H_0=H$.
The associated short exact sequences
\begin{equation}\label{eq:recognition-cycles}
0\longrightarrow H_n\longrightarrow J_n\longrightarrow H_{n+1}\longrightarrow0
\end{equation}
are conflations in $\cB$ with each $J_n$ injective in $\cB$ for $n\in \Z$.
In particular, $J_n\in\W(\X)$ for every $n\in\Z$. Since $\W(\X)$ is thick by
Lemma~\ref{lem:stalk-thick}, all the objects $H_n$ belong
to $\W(\X)$.
Applying Lemma~\ref{lem:K-exact} to
\eqref{eq:recognition-cycles}, we obtain conflations
\[
0\longrightarrow K_q(H_n)\longrightarrow K_q(J_n)\longrightarrow K_q(H_{n+1})\longrightarrow0
\]
in $\cA$ for every $q\in\Q$ and $n\in\Z$.
Since $(S_q,K_q)$ is an adjoint pair and $S_q$ is exact,
it follows that $K_q(J_n)$ is injective in $\cA$.
By dimension shifting and \eqref{eq:finite-base}, one has
\[
\Ext^1_{\Fex}(N,K_q(H))
\cong\Ext^{d+1}_{\Fex}(N,K_q(H_{-d}))=0
\]
for any $N\in \Mod{A}.$ Thus $K_q(H)$ is injective in $\cA$, that is, $K_q(H)\in\Y$ by Lemma \ref{lem:coefficient-exact}.

By \cite[Proposition~5.7]{HJ24}, there is an objectwise split exact sequence
\begin{equation}\label{eq:recognition-canonical}
0\longrightarrow H\xrightarrow{\eta^H}\mathbb G(H)\longrightarrow\mathbb C(H)\longrightarrow0,
\end{equation} where $\mathbb G(H)=\prod_{p\in\Q}G_p(H(p))$.
It is therefore a conflation in $\cB$.
Since $H\in\W(\X)$, we have that $K_q(\eta^H)$ is an inflation in $\cA$ for every $q\in\Q$ by Lemma~\ref{lem:K-exact}.
Note that $K_q$ preserves products. It follows from
\cite[Lemma~7.28]{HJ22} that there are natural isomorphisms $K_q\mathbb G(H)
\cong \prod_{p\in\Q}K_qG_p(H(p))\cong H(q).$
Under this identification, $K_q(\eta_H)$ is the canonical
inclusion $\iota_q:K_q(H)\to H(q)$.
Since $K_q(H)$ is injective in $\cA$, this inflation splits.
Choose a retraction $\pi_q:H(q)\to K_q(H)$ with
$\pi_q\iota_q=1_{K_q(H)}$.
For each $q\in\Q$, let $\eta_{q}^{H}:H\to G_q(H(q))$ be the unit
of the adjunction $(E_q,G_q)$ at $H$.  Define $\phi_q$ by the composite
\[
\phi_q\colon H\xrightarrow{\eta_q^H}G_q(H(q))
\xrightarrow{G_q(\pi_q)}G_q(K_q(H)).
\]
By the universal property of the product, there is a morphism
\[
\phi\colon H\longrightarrow\prod_{q\in\Q}G_q(K_q(H)).
\]
Since $K_q$ commutes with products, it follows from
\cite[Lemma 7.28]{HJ22} that
$K_q(\phi)=K_q(\phi_q)=\mathrm{id}_{K_q(H)}$.

We show that $\phi$ is an isomorphism. Since each $K_p$ is left exact, we have
$K_p(\Ker\phi)\cong\Ker(K_p(\phi))=0$ for every $p\in\Q$.
By the nilpotence of $\rQ$ and \cite[Proposition~7.19]{HJ22},
it follows that $\Ker\phi=0$. Hence $\phi$ is a monomorphism.
Now consider the short exact sequence
\[
0\longrightarrow H\xrightarrow{\phi}\prod_{q\in\Q}G_q(K_q(H))\longrightarrow \Coker\phi\longrightarrow0.
\]
For each $q\in\Q$,  $S_q(A)$ takes projective values.
Thus every short exact sequence with quotient $S_q(A)$ splits
objectwise and belongs to $\QFex$. It follows that
\[
\Ext^1_{\Q,A}(S_q(A),H)
\cong\Ext^1_{\QFex}(S_q(A),H)=0,
\]
where the vanishing follows from $A\in\X$ and $H\in\W(\X)$.
Under the adjunction $(S_q,K_q)$,
$\Hom_{\Q,A}(S_q(A),\phi)$ identifies with
$\Hom_A(A,K_q(\phi))$ and is therefore an isomorphism.
It follows that
\[
\Hom_A(A,K_q(\Coker\phi))\cong\Hom_{\Q,A}(S_q(A),\Coker\phi)=0.
\]
Hence $K_q(\Coker\phi)=0$ for every $q\in\Q$, and so $\Coker\phi=0$ by \cite[Proposition 7.19]{HJ22}.
This proves that $\phi$ is an isomorphism.
Since $K_q(H)\in\Y$ for every $q\in\Q$, it follows from Lemma~\ref{lem:exactness}
that $H$ is injective in $\cB$, as desired.
\end{proof}

The following theorem identifies both $\W(\X)$ and $\W(\Y)$ with the common class $\W$ of trivial objects in the model structures constructed in Proposition~\ref{prop:finite-model}.

\begin{thm}\label{thm:stalk}
Let $(\X,\Y)$ be an admissible balanced pair of finite dimension $d$
in $\Mod{A}$. Then
\[
\begin{aligned}
\W(\X)=\W(\Y)=\W
&=\{M\in\cB\mid\pd_{\QFex}M\le d\}=\{M\in\cB\mid\id_{\QFex}M\le d\}.
\end{aligned}
\]
\end{thm}
\begin{proof}
By Proposition~\ref{prop:finite-model},
$(\GPrj(\cB),\W)$ and $(\W,\GInj(\cB))$ are cotorsion pairs in $\cB$.
Since $S_q(X)\in\GPrj(\cB)$ and $S_q(Y)\in\GInj(\cB)$
for all $q\in\Q$, $X\in\X$, and $Y\in\Y$, it follows that $
\W\subseteq\W(\X)\cap\W(\Y).$

Let $M\in\W(\X)$. Set $H_0=M$ and choose conflations in $\cB$
\[
0\to H_i\to I_i\to H_{i+1}\to 0
\]
with $I_i\in\Inj(\cB)$ for $0\le i<d$.
By Lemma~\ref{lem:exactness}, we have conflations
\[
0\to H_i(q)\to I_i(q)\to H_{i+1}(q)\to 0
\]
in $\cA$ with $I_i(q)\in\Inj(\cA)$. By dimension shifting and
\eqref{eq:finite-base} one has
\[
\Ext^1_{\Fex}(N,H_d(q))
\cong\Ext^{d+1}_{\Fex}(N,M(q))=0
\]
for $N\in\cA.$
Hence $H_d(q)\in\Inj(\cA)=\Y$ for every $q\in\Q$.
Since $H_0\in\W(\X)$ and each $I_i\in\W(\X)$, it follows from Lemma~\ref{lem:stalk-thick} that
$H_d\in\W(\X)$. Thus Lemma~\ref{lem:injective-recognition} yields
$H_d\in\RepQ{\Y}\cap\W(\X)=\Inj(\cB)$,
whence $\id_{\QFex}M\le d.$
Thus
\[
\W(\X)
\subseteq\{M\in\cB\mid\id_{\QFex}M\le d\}
\subseteq\W\subseteq\W(\X).
\]
Dually, we have
\[
\W(\Y)
\subseteq\{M\in\cB\mid\pd_{\QFex}M\le d\}
\subseteq\W\subseteq\W(\Y).
\]
These inclusions prove all the asserted equalities.
\end{proof}

\begin{dfn}\label{def:relative-D}
The \emph{relative $\Q$-shaped derived category} associated with $\Fex$ is the common homotopy category of the projective and injective exact model structures on $\cB$ in Proposition~\ref{prop:finite-model}; that is,
\[
\mathbf D_{\Q}^{\Fex}(A)
:=\Ho(\cB)
=\{\text{weak equivalences}\}^{-1}\cB.
\]
Here the weak equivalences are taken in either model structure, as the two classes coincide.
\end{dfn}

\begin{rmk}\label{rem:relative-ordinary-comparison}
The relative category $\mathbf D_{\Q}^{\Fex}(A)$ gives a factorization
of the canonical functor $\KQ\to\DQ$ into two Verdier localizations.
To see this, let $\mathscr F_{\mathrm{ab}}$ denote the abelian exact
structure on $\Mod{A}$. The inclusions of exact structures and of their
corresponding classes of trivial objects are
\[
\mathscr F_{\spx}\subseteq\Fex\subseteq\mathscr F_{\mathrm{ab}},
\qquad
\operatorname{Ctr}_{\Q}(A)\subseteq\W\subseteq\EE.
\]
Indeed, for $M\in\Mod{\Q,A}$, $\pd_{\Fex} M(q) \le d$ for every $q\in\Q$. Applying
the functors $F_q$ and taking coproducts gives
$\pd_{\QFex}\oplus_{q\in\Q}F_{q}(M(q))\le d$ by Lemma~\ref{lem:exactness}.
Since every contractible object is a direct summand of some
$\oplus_{q\in\Q}F_{q}(M(q))$ by \cite[Proposition 3.1]{MY}, it follows from Proposition~\ref{prop:finite-model} that
$\operatorname{Ctr}_{\Q}(A)\subseteq\W$.
For the other inclusion, let $M\in\W$. Since $A\in\X$ and every
extension with quotient $S_q(A)$ splits objectwise, it follows from
Theorem~\ref{thm:stalk} that
\[
\Ext^1_{\Q,A}(S_q(A),M)
\cong\Ext^1_{\QFex}(S_q(A),M)=0
\]
for all $q\in\Q.$
Consequently, $M\in\EE$ by \cite[Lemma 1.10]{HJ26}.

By \cite[Proposition~6.2]{SV26}, the identity on $\Mod{\Q,A}$ induces
the Verdier localization functors $q_{\Fex}$ and $q_{\mathrm{ab}}$
in the diagram below. Since $\W\subseteq\EE$, by the universal property
of $q_{\Fex}$, we have the induced Verdier localization $L_{\Fex}$,
and the diagram commutes up to natural isomorphism:
\[
\begin{CD}
\KQ @>{q_{\Fex}}>> \mathbf D_{\Q}^{\Fex}(A)\\
@V{q_{\mathrm{ab}}}VV @VV{L_{\Fex}}V\\
\DQ @= \DQ.
\end{CD}
\]
Thus
\[
\KQ/\Ker q_{\Fex}\simeq\mathbf D_{\Q}^{\Fex}(A)
\quad\text{and}\quad
\mathbf D_{\Q}^{\Fex}(A)/\Ker L_{\Fex}\simeq\DQ.
\]
In the general construction of \cite{SV26}, the split
and abelian exact structures recover, respectively,
\[
\mathbf D_{\Q}^{\mathscr F_{\spx}}(A)\simeq\KQ
\quad\text{and}\quad
\mathbf D_{\Q}^{\mathscr F_{\mathrm{ab}}}(A)\simeq\DQ;
\]
see \cite[Proposition~4.19 and Examples~5.4,~5.7]{SV26}.
\end{rmk}

We next describe the stable categories that occur in the two models.
\begin{prp}\label{prop:split-frobenius}
Let $\mathcal U$ be a full additive subcategory of $\Mod{A}$ closed
under direct summands. The objectwise split exact structure makes $\RepQ{\mathcal U}$ a
Frobenius category. The inclusion
$\RepQ{\mathcal U}\hookrightarrow\Mod{\Q,A}_{\os}$ induces a triangle
equivalence
\[
\underline{\RepQ{\mathcal U}}
\xrightarrow{\ \sim\ }\mathbf K_{\Q}(\mathcal U),
\]
where $\mathbf K_{\Q}(\mathcal U)$ denotes the full triangulated
subcategory of $\KQ$ whose objects are $\Bbbk$-linear functors $\Q\to \mathcal U$.
\end{prp}

\begin{proof}
Let $0\to M'\to M\to M''\to 0$ be a conflation in $\Mod{\Q,A}_{\os}$ with
$M',M''\in\RepQ{\mathcal U}$. For every $p\in\Q$, we have $
M(p)\cong M'(p)\oplus M''(p)\in\mathcal U.$
Thus $\RepQ{\mathcal U}$ is extension closed in $\Mod{\Q,A}_{\os}$
and inherits the objectwise split exact structure from $\Mod{\Q,A}_{\os}$.

Let $M\in\RepQ{\mathcal U}$. By \cite[Proposition 5.7]{HJ24}, there are two objectwise split short exact sequences
\[
\begin{gathered}
0\to \mathbb{K}(M)\to\mathbb F(M)
\xrightarrow{\varepsilon_M}M\to 0\quad\text{and}\quad
0\to M\xrightarrow{\eta_M}\mathbb G(M)
\to\mathbb{C}(M)\to 0,
\end{gathered}
\]
where $$
\mathbb F(M)(p)=\bigoplus_{q\in\Q}\Q(q,p)\otimes_{\kk}M(q) \quad\text{and}\quad
\mathbb G(M)(p)=\prod_{q\in\Q}\Hom_{\kk}\bigl(\Q(p,q),M(q)\bigr).
$$
Since $\Q$ is Hom-finite and $\mathcal U$ is closed under direct summands,  one has $
\mathbb F(M)(p)\in\mathcal U$ and
$\mathbb G(M)(p)\in\mathcal U$
for any $p\in\Q.$
We mention that $\mathbb F(M)$ and $\mathbb G(M)$ are contractible objects. It follows that $\RepQ{\mathcal U}$ has enough projectives and enough
injectives. The projective objects are precisely the summands of objects of
the form $\bigoplus_q F_q(U_q)$ and the injective objects are the
summands of objects of the form $\prod_q G_q(U_q)$ with $U_q\in\mathcal U$.
By \cite[Lemma 3.4 and Proposition 3.7]{HJ24}, one has
\[
\bigoplus_{q\in\Q}F_q(U_q)
\cong\bigoplus_{q\in\Q}G_{\mathbb S(q)}(U_q)
\cong\prod_{q\in\Q}G_{\mathbb S(q)}(U_q).
\]
As $\mathbb S$ is an autoequivalence, the two classes coincide.
Hence $\RepQ{\mathcal U}$ is a Frobenius category.

The inclusion $\RepQ{\mathcal U}\hookrightarrow\Mod{\Q,A}_{\os}$ is full, exact and preserves projective-injective objects. It therefore induces a full triangle functor
$\underline{\RepQ{\mathcal U}}\to\KQ$ by \cite[Chapter 1, Lemma 2.8]{Happel}. To prove faithfulness,
let $f\colon M\to N$ be a morphism in $\RepQ{\mathcal U}$, and suppose
that $f=0$ in $\KQ$.
Then $f=ba$ for some contractible object $T$ as in the diagram
\[
\xymatrix@C=3.2em@R=2.4em{
  & & \mathbb{F}(N) \ar@{->>}[d]^{\varepsilon_N} \\
  M \ar[r]_{a}
    & T \ar[r]_{b} \ar@{-->}[ur]^{\widetilde{b}}
    & N
}
\]
Since $T$ is projective in $\Mod{\Q,A}_{\os}$, there exists a lift
$\widetilde b\colon T\to\mathbb F(N)$ satisfying
$\varepsilon_N\widetilde b=b$.
Consequently, $f=\varepsilon_N\widetilde b a$ factors through the
projective-injective object $\mathbb F(N)$ of $\RepQ{\mathcal U}$,
and hence vanishes in $\underline{\RepQ{\mathcal U}}$.
This proves faithfulness. So the induced functor is fully faithful, and its essential image is $\mathbf K_{\Q}(\mathcal U)$ by definition.
\end{proof}

\begin{lem}\label{lem:stable-identification}
The inclusions of $\GPrj(\cB)$ and $\GInj(\cB)$ into $\Mod{\Q,A}_{\os}$
induce triangle equivalences
\[
\underline{\GPrj(\cB)}\xrightarrow{\ \sim\ }\mathbf K_{\Q}(\X)
\quad\text{and}\quad
\underline{\GInj(\cB)}\xrightarrow{\ \sim\ }\mathbf K_{\Q}(\Y).
\]
\end{lem}

\begin{proof}
By Proposition~\ref{prop:finite-model}, $\GPrj(\cB)=\RepQ{\X}$.
Let $0\to L\to M\to N\to0$ be a conflation in $\cB$ with terms in
$\RepQ{\X}$. For each $q\in\Q$, the conflation
\[
0\longrightarrow L(q)\longrightarrow M(q)\longrightarrow N(q)\longrightarrow0
\]
in $\cA$ splits because $N(q)\in\X=\Prj(\cA)$. Conversely, every
objectwise split short exact sequence in $\RepQ{\X}$ is a conflation
in $\cB$. Thus the exact structure inherited from $\cB$ agrees with
the objectwise split exact structure on $\RepQ{\X}$.  Under this identification, Proposition~\ref{prop:split-frobenius}
applied with $\mathcal U=\X$ shows that the inclusion
$\RepQ{\X}\hookrightarrow\Mod{\Q,A}_{\os}$ induces a triangle equivalence
$\underline{\GPrj(\cB)} \xrightarrow{\ \sim\ } \mathbf K_{\Q}(\X).$

The dual argument for $\GInj(\cB)=\RepQ{\Y}$ gives the second equivalence.
\end{proof}

\begin{thm}\label{thm:equivalence}
Let $(\X,\Y)$ be an admissible balanced pair of finite dimension in
$\Mod{A}$. The inclusions of $\RepQ{\X}$ and $\RepQ{\Y}$ into $\cB$,
followed by localization, induce triangle equivalences
\[
\mathbf K_{\Q}(\X)\xrightarrow{\ \sim\ }\mathbf D_{\Q}^{\Fex}(A)
\xleftarrow{\ \sim\ }\mathbf K_{\Q}(\Y).
\]
\end{thm}

\begin{proof}
By Proposition~\ref{prop:finite-model}, the cofibrant-fibrant objects
in the projective model structure on $\cB$ are the objects of
$\GPrj(\cB)$. In the injective model structure they are the objects
of $\GInj(\cB)$. In each case, localization induces a triangle
equivalence from the stable category of the cofibrant-fibrant objects
to the homotopy category; see \cite{Gillespie} and
\cite[Proposition~A.11]{GS}. Thus, by Definition~\ref{def:relative-D},
we have triangle equivalences
\[
\underline{\GPrj(\cB)}\xrightarrow{\ \sim\ }\mathbf D_{\Q}^{\Fex}(A)
\xleftarrow{\ \sim\ }\underline{\GInj(\cB)}.
\]
By Lemma \ref{lem:stable-identification},  we obtain the asserted equivalences.
\end{proof}

\section{Applications to left-Gorenstein rings}\label{sec:restrictions-compacts}

Throughout this subsection, we assume that $A$ is a left-Gorenstein ring; that is, a left $A$-module has finite projective dimension if and only if it has finite injective dimension (see \cite{Be}). We denote by ${}_A\GPrj$ and ${}_A\GInj$ the full subcategories of $\Mod{A}$ consisting of Gorenstein projective and Gorenstein injective left $A$-modules, respectively.
By \cite[Lemma~5.1]{Chen}, $({}_A\GPrj,{}_A\GInj)$ is then an admissible balanced pair of finite dimension.

Let $\mathscr F_{\Gor}$ denote the exact structure on $\Mod{A}$
associated with the balanced pair $({}_A\GPrj,{}_A\GInj)$.
A short exact sequence in $\Mod{A}$
\[
\sigma:\quad 0\longrightarrow L\xrightarrow{u}M\xrightarrow{v}N\longrightarrow0
\]
belongs to $\mathscr F_{\Gor}$ if and only if the map
\[
\Hom_A(G,M)\xrightarrow{\Hom_A(G,v)}\Hom_A(G,N)
\]
is surjective for every $G\in{}_A\GPrj$. By balancedness, this is
equivalent to surjectivity of
\[
\Hom_A(M,J)\xrightarrow{\Hom_A(u,J)}\Hom_A(L,J)
\]
for every $J\in{}_A\GInj$. By Lemma~\ref{lem:coefficient-exact},
the projective and injective objects of $(\Mod{A},\mathscr F_{\Gor})$
are precisely the Gorenstein projective and Gorenstein injective
$A$-modules, respectively.

Write $\cB_{\Gor}=(\Mod{\Q,A},{}_{\Q}\mathscr F_{\Gor})$ for the
induced exact category. A short exact sequence $\tau$ in $\Mod{\Q,A}$
is a conflation in $\cB_{\Gor}$ if and only if
$E_q(\tau)\in\mathscr F_{\Gor}$ for every $q\in\Q$.
By Proposition~\ref{prop:finite-model}, the projective and injective
model structures on $\cB_{\Gor}$ have the same class of trivial
objects, which we denote by
\[
\begin{aligned}
\W_{\Gor}
&=\{M\in\Mod{\Q,A}\mid
      \pd_{{}_{\Q}\mathscr F_{\Gor}}M<\infty\}\\
&=\{M\in\Mod{\Q,A}\mid
      \id_{{}_{\Q}\mathscr F_{\Gor}}M<\infty\}.
\end{aligned}
\]
Here both dimensions are computed in the exact category $\cB_{\Gor}$.

Since $A$ is left-Gorenstein, it follows from \cite{Be} that
\[
{}_A\Prj^{<\infty}
:=\{L\in\Mod{A}\mid \pd_A L<\infty\}
 =\{L\in\Mod{A}\mid \id_A L<\infty\}.
\]
It is easy to check that $\RepQ{{}_A\Prj^{<\infty}}$ is closed under extensions in $\Mod{\Q,A}$, and hence is an exact category.

\begin{lem}\label{lem:small-representations}
The exact category $\RepQ{{}_A\Prj^{<\infty}}$ is an idempotent complete good
 Gorenstein exact category with
$$\GPrj\bigl(\RepQ{{}_A\Prj^{<\infty}}\bigr)=\RepQ{{}_A\Prj}$$
and
$$\GInj\bigl(\RepQ{{}_A\Prj^{<\infty}}\bigr)=\RepQ{{}_A\Inj}.$$
The inclusion $j:\RepQ{{}_A\Prj^{<\infty}}\hookrightarrow\cB_{\Gor}$
is exact and preserves projectives and injectives.
\end{lem}
\begin{proof}
Since $A$ is left-Gorenstein, there exists an integer $d\geq 0$ such that
$\pd_A L\leq d$ and $\id_A L\leq d$ for every $L\in{}_A\Prj^{<\infty}$.
The subcategory ${}_A\Prj^{<\infty}$ is closed under direct summands
in $\Mod{A}$. It follows objectwise that $\RepQ{{}_A\Prj^{<\infty}}$
is closed under direct summands in $\Mod{\Q,A}$ and is therefore
idempotent complete.

Let $M\in\RepQ{{}_A\Prj^{<\infty}}$. It follows from \cite[Proposition~3.12]{HJ22} that there are
exact sequences in $\Mod{\Q,A}$
\[
\begin{gathered}
0\to\Ker p\to
\bigoplus_{q\in\Q}F_q(P_q)\xrightarrow{p}M\to0\quad \text{and}\quad
0\to M\xrightarrow{i}
\prod_{q\in\Q}G_q(I_q)\to\Coker i\to 0
\end{gathered}
\]
with $P_q\in{}_A\Prj$ and $I_q\in{}_A\Inj$. For each $p\in\Q$, the evaluation functor $E_p$ preserves
projectives and injectives because its adjoints $F_p$ and $G_p$ are
exact. Consequently,
\[
\bigoplus_{q\in\Q}F_q(P_q)\in\RepQ{{}_A\Prj}
\quad\text{and}\quad
\prod_{q\in\Q}G_q(I_q)\in\RepQ{{}_A\Inj},
\]
implying that $\Ker p$ and $\Coker i$ also lie in
$\RepQ{{}_A\Prj^{<\infty}}$.
Hence the displayed sequences are conflations in this
exact category. Their middle terms are projective and
injective, respectively. If $M$ is projective in $\RepQ{{}_A\Prj^{<\infty}}$, the deflation $p$
admits a section, so $M$ is a direct summand of
$\bigoplus_{q\in\Q} F_q(P_q)$. Dually, if $M$ is injective in this
exact category, the inflation $i$ admits a retraction, so $M$ is a
direct summand of $\prod_{q\in\Q} G_q(I_q)$.

Since $A$ is left-Gorenstein, each projective $A$-module $P_q$
admits an injective resolution
\[
0\longrightarrow P_q\longrightarrow I_q^0\longrightarrow\cdots
\longrightarrow I_q^d\longrightarrow0.
\]
Put $J^i=\prod_{q\in\Q}G_{\mathbb S(q)}(I_q^i)$. Then each $J^i$ is injective in $\Mod{\Q,A}$. Applying
$G_{\mathbb S(q)}$ to these injective resolutions and taking products gives
the following exact sequence.
\[
0\longrightarrow
\prod_{q\in\Q}G_{\mathbb S(q)}(P_q)
\longrightarrow J^0\longrightarrow\cdots
\longrightarrow J^d\longrightarrow0.
\]
We mention that $\prod_{q\in\Q}G_{\mathbb S(q)}(P_q)\cong\bigoplus_{q\in\Q}F_q(P_q)$ by \cite[Lemma 3.4 and Proposition 3.7]{HJ24}. It follows that $\id_{\Q,A}\bigoplus_{q\in\Q}F_q(P_q)\leq d$.
Passing to direct summands, we conclude that
every projective object has injective dimension at most $d$; see \cite[Proposition 3.12]{HJ22}. Dually, we can show that every injective objects has projective dimension at most $d$. Hence
$\RepQ{{}_A\Prj^{<\infty}}$ is a $d$-Gorenstein exact category.
By Proposition~\ref{prop:split-frobenius}, $\RepQ{{}_A\Prj}$ is
Frobenius, and its projective-injective objects are precisely the
projective objects in $\Mod{\Q,A}$. Let $P\in\RepQ{{}_A\Prj}$. Choose a projective resolution and an
injective resolution of $P$ in the Frobenius category
$\RepQ{{}_A\Prj}$. Their terms are projective-injective and hence
projective in $\RepQ{{}_A\Prj^{<\infty}}$. Splicing at $P$ gives
a complex $T^\bullet$ with conflations
\begin{equation}\label{lem:small-representations.1}
0\longrightarrow Z^i\xrightarrow{u^i}T^i
\xrightarrow{v^i}Z^{i+1}\longrightarrow0
\end{equation}
with $Z^0=P$ and $i\in \Z.$
The differential $d^i=u^{i+1}v^i$ factors through $Z^{i+1}$:
\[
\xymatrix@C=1.3em@R=1.5em{
  \cdots \ar[r]
  & T^{-1} \ar[rr]^{d^{-1}} \ar[dr]_{v^{-1}}
  & & T^0 \ar[rr]^{d^0} \ar[dr]_{v^0}
  & & T^1 \ar[r] & \cdots \\
  & & Z^0=P \ar[ur]_{u^0}
  & & Z^1 \ar[ur]_{u^1} & &
}
\]
Thus $\operatorname{im}d^{i-1}=u^i(Z^i)=\ker d^i$ for every $i$.
The displayed conflations are also conflations in
$\RepQ{{}_A\Prj^{<\infty}}$, so $T^\bullet$ is acyclic there.
Let $U$ be projective in
$\RepQ{{}_A\Prj^{<\infty}}$. Since $U$ is injective in the Frobenius category
$\RepQ{{}_A\Prj}$, applying $\Hom_{\Q,A}(-,U)$ to \eqref{lem:small-representations.1} gives a short exact sequence
\[
0\longrightarrow\Hom_{\Q,A}(Z^{i+1},U)
\xrightarrow{(v^i)^*}\Hom_{\Q,A}(T^i,U)
\xrightarrow{(u^i)^*}\Hom_{\Q,A}(Z^i,U)\longrightarrow0.
\]
Hence $\Hom_{\Q,A}(T^\bullet,U)$ is acyclic. As
$Z^0(T^\bullet)\cong P$, the complex $T^\bullet$ is a complete
projective resolution of $P$ in $\RepQ{{}_A\Prj^{<\infty}}$.

Conversely, let $M=Z^0(T^\bullet)$ for a complete projective
resolution $T^\bullet$ in $\RepQ{{}_A\Prj^{<\infty}}$. For each $q\in\Q$,
$T^\bullet(q)$ is an acyclic complex of projective $A$-modules,
and its cycles have projective dimension at most $d$. By dimension
shifting, one has
\[
\Ext_A^1(M(q),N)
\cong \Ext_A^{d+1}\bigl(Z^d(T^\bullet(q)),N\bigr)=0
\]
for all $N\in\Mod{A}.$
Hence $M(q)$ is projective for every $q$.
This proves the equality $\GPrj\bigl(\RepQ{{}_A\Prj^{<\infty}}\bigr)=\RepQ{{}_A\Prj}$.
The equality for Gorenstein injective objects follows
by duality.

We now verify goodness. Write
$\mathcal C=\RepQ{{}_A\Prj^{<\infty}}$.
Let $G\in\operatorname{LP}(\mathcal C)$.
For every $q\in\Q$ and $P\in{}_A\Prj$, the object
$G_q(P)$ is projective in $\mathcal C$. Since $E_{q}$ preserves projective resolutions,
the adjunction $(E_q,G_q)$ induces an isomorphism
\[
\Ext_A^n(G(q),P)
\cong \Ext_{\mathcal C}^n(G,G_q(P))=0
\]
for all $n>0.$
Since $G(q)$ has finite projective dimension, choose a finite projective resolution
\[
0\longrightarrow P_m\longrightarrow\cdots
\longrightarrow P_1\longrightarrow P_0
\xrightarrow{\varepsilon}G(q)\longrightarrow0.
\]
If $m=0$, then $G(q)$ is projective. Suppose $m\geq1$ and put
$K=\Ker\varepsilon$. Since
$\Ext_A^i(G(q),P_j)=0$ for all $i>0$ and $0\leq j\leq m$,
it follows that
\[
\Ext_A^1(G(q),K)
\cong\Ext_A^m(G(q),P_m)=0.
\]
Consequently, the exact sequence
\[
0\longrightarrow K\longrightarrow P_0
\xrightarrow{\varepsilon}G(q)\longrightarrow0
\]
splits. Thus $G(q)$ is a direct summand of the projective module
$P_0$, and hence is projective. Hence
$G\in\RepQ{{}_A\Prj}=\GPrj(\mathcal C)$.
The reverse inclusion follows from total acyclicity. So $\operatorname{LP}(\mathcal C)=\RepQ{{}_A\Prj}$.
By the dual argument, we obtain $\operatorname{RI}(\mathcal C)=\RepQ{{}_A\Inj}.$
Consequently, $\RepQ{{}_A\Prj^{<\infty}}$ is a good Gorenstein exact category.

Finally, $\Ext_A^1(G,L)=0$ for every $G\in{}_A\GPrj$ and
$L\in{}_A\Prj^{<\infty}$. Thus every short exact sequence in
${}_A\Prj^{<\infty}$ belongs to $\mathscr F_{\Gor}$. Hence the inclusion $j$ is exact. By Lemma~\ref{lem:exactness},
$j$ preserves projective and injective objects, as desired.
\end{proof}

\begin{thm}\label{thm:restriction}
Let $A$ be left-Gorenstein, and let $\Phi$ be the equivalence of
Theorem~\ref{thm:equivalence} for the balanced pair $({}_A\GPrj,{}_A\GInj)$.
Then there is a triangle equivalence $\Phi_0:\KP\to\KI$ such that the
following diagram commutes up to natural isomorphism
\[
\begin{CD}
\KP @>{\Phi_0}>{\sim}> \KI\\
@V{i_{\Prj}}VV @VV{i_{\Inj}}V\\
\mathbf K_{\Q}({}_A\GPrj) @>{\Phi}>{\sim}> \mathbf K_{\Q}({}_A\GInj).
\end{CD}
\]
Here $i_{\Prj}$ and $i_{\Inj}$ are the fully faithful triangle functors
induced by inclusion.
\end{thm}
\begin{proof}
By Lemma~\ref{lem:small-representations}, $\RepQ{{}_A\Prj^{<\infty}}$
is an idempotent complete good Gorenstein exact category.
It follows from \cite[Example~A.14]{GS} that there are hereditary projective
and injective model structures on $\RepQ{{}_A\Prj^{<\infty}}$ with the same weak
equivalences. Their common class of trivial objects consists precisely of the objects of finite projective dimension in this exact category. This class coincides with the class of objects of finite injective dimension; see \cite[Proposition~A.9]{GS}.

By Lemma~\ref{lem:small-representations} and
\cite[Example~A.14]{GS}, the categories of cofibrant-fibrant
objects are $\RepQ{{}_A\Prj}$ and $\RepQ{{}_A\Inj}$ in the
projective and injective model structures, respectively.
Both inherit the objectwise split exact structure.
Their stable categories are therefore $\KP$ and $\KI$ by
Proposition~\ref{prop:split-frobenius}.
Applying \cite[Proposition~A.11]{GS} gives a triangle
equivalence $\KP\simeq\KI$.

We next compare these equivalences with those of
Theorem~\ref{thm:equivalence}. By Lemma~\ref{lem:small-representations},
$j$ is exact and preserves projectives. Let $M$ belong to the common class of trivial objects of the two
model structures on $\RepQ{{}_A\Prj^{<\infty}}$. Then $M$ admits a finite projective
resolution in this exact category. Since $j$ is exact and preserves
projectives, applying $j$ gives a finite projective resolution of
$j(M)$ in $\cB_{\Gor}$. Hence $j(M)\in\W_{\Gor}$ by
Proposition~\ref{prop:finite-model}.
It follows from \cite{Gillespie} that $j$ preserves weak equivalences, and so the induced functor $\Ho(j):\Ho\bigl(\RepQ{{}_A\Prj^{<\infty}}\bigr)\to \Ho(\cB_{\Gor})$
is a triangle functor.

Since the horizontal functors below are induced by inclusion and
localization, both squares commute up to natural isomorphism:
\[
\begin{CD}
\KP @>{a_P}>> \Ho\bigl(\RepQ{{}_A\Prj^{<\infty}}\bigr) @<{a_I}<< \KI\\
@V{i_{\Prj}}VV @VV{\Ho(j)}V @VV{i_{\Inj}}V\\
\mathbf K_{\Q}({}_A\GPrj) @>{b_P}>> \Ho(\cB_{\Gor})
@<{b_I}<< \mathbf K_{\Q}({}_A\GInj).
\end{CD}
\]
All four horizontal functors are triangle equivalences. Choose a
quasi-inverse of $a_I$ and set $\Phi_0=a_I^{-1}a_P$.
By Theorem~\ref{thm:equivalence}, $b_I\Phi\cong b_P$. Hence
\[
b_I i_{\Inj}\Phi_0
\cong \Ho(j)a_I\Phi_0
\cong \Ho(j)a_P
\cong b_P i_{\Prj}
\cong b_I\Phi i_{\Prj}.
\]
Since $b_I$ is an equivalence, this gives the required natural
isomorphism $i_{\Inj}\Phi_0\cong\Phi i_{\Prj}$.
\end{proof}

Let $Q_P$ and $Q_I$ be the composite triangle functors
\[
\begin{aligned}
Q_P\colon\KP
&\xrightarrow{\mathrm{incl}}\KQ
\xrightarrow{q_{\mathrm{ab}}}\DQ,\\
Q_I\colon\KI
&\xrightarrow{\mathrm{incl}}\KQ
\xrightarrow{q_{\mathrm{ab}}}\DQ,
\end{aligned}
\]
where the first arrows are the canonical inclusions and
$q_{\mathrm{ab}}$ is the Verdier localization of
\cite[Theorem~6.11]{SV26}. Set
\[
\KAP=\Ker Q_P
\quad \text{and}\quad
\KAI=\Ker Q_I.
\]
Then $\KAP$ and $\KAI$ are triangulated subcategories of $\KQ$ consisting of exact objects.

\begin{prp}\label{prop:localization-compatible}
Let $A$ be left-Gorenstein, and let $\Phi_0$ be the triangle
equivalence constructed in Theorem~\ref{thm:restriction}.
There is a natural isomorphism $Q_I\Phi_0\cong Q_P$.
Consequently, $\Phi_0$ restricts to a triangle equivalence
$\Phi_{\mathrm{ac}}\colon\KAP\to\KAI$, and the diagram
\[
\begin{CD}
\KAP @>{i_{P*}}>> \KP @>{Q_P}>> \DQ\\
@V{\Phi_{\mathrm{ac}}}V{\sim}V @V{\Phi_0}V{\sim}V @|\\
\KAI @>{i_{I*}}>> \KI @>{Q_I}>> \DQ
\end{CD}
\]
commutes up to natural isomorphism.
\end{prp}

\begin{proof}
Define $R_P$ and $R_I$ by the composites
\[
\begin{aligned}
R_P\colon\KP
&\xrightarrow{\mathrm{incl}}\KQ
\xrightarrow{q_{\mathscr F_{\Gor}}}
\mathbf D_{\Q}^{\mathscr F_{\Gor}}(A),\\
R_I\colon\KI
&\xrightarrow{\mathrm{incl}}\KQ
\xrightarrow{q_{\mathscr F_{\Gor}}}
\mathbf D_{\Q}^{\mathscr F_{\Gor}}(A).
\end{aligned}
\]
By Theorem~\ref{thm:restriction}, we obtain the following commutative diagram up to natural isomorphism:
\[
\begin{CD}
\KP @>{\Phi_0}>{\sim}> \KI\\
@V{R_P}VV @VV{R_I}V\\
\mathbf D_{\Q}^{\mathscr F_{\Gor}}(A)
@= \mathbf D_{\Q}^{\mathscr F_{\Gor}}(A)\\
@V{L_{\mathscr F_{\Gor}}}VV
@VV{L_{\mathscr F_{\Gor}}}V\\
\DQ @= \DQ.
\end{CD}
\]
By Remark~\ref{rem:relative-ordinary-comparison}, the vertical
composites are naturally isomorphic to $Q_P$ and $Q_I$,
respectively. Thus the outer square gives
$Q_I\Phi_0\cong Q_P$.
Consequently, for $P\in\KP$, one has
\[
\begin{aligned}
P\in\KAP
&\Longleftrightarrow Q_P(P)\cong0\\
&\Longleftrightarrow Q_I(\Phi_0(P))\cong0\\
&\Longleftrightarrow \Phi_0(P)\in\KAI.
\end{aligned}
\]
Thus $\Phi_0$ restricts to a triangle equivalence $
\Phi_{\mathrm{ac}}\colon\KAP\xrightarrow{\ \sim\ }\KAI,$
as desired.
\end{proof}

\begin{dfn} [{\cite[Definition~4.2]{HJ24}}]
Let $\mathcal T$ be an additive category with arbitrary set-indexed
coproducts. An object $C\in\mathcal T$ is \emph{compact} if, for every
set-indexed family $\{X_i\}_{i\in I}$ in $\mathcal T$, the canonical map
\[
\bigoplus_{i\in I}\Hom_{\mathcal T}(C,X_i)
\longrightarrow
\Hom_{\mathcal T}\!\left(C,\bigoplus_{i\in I}X_i\right)
\]
is an isomorphism. We denote by $\mathcal T^c$ the full subcategory
of compact objects.
\end{dfn}

\begin{dfn}[{\cite[Definition~4.3]{HJ24}}]
Let $\mathcal T$ be a triangulated category with arbitrary set-indexed
coproducts.
\begin{enumerate}
\item[(1)] The category $\mathcal T$ is \emph{compactly generated}
if there is a set $\mathcal G\subseteq\mathcal T^c$ such that
if an object $X\in\mathcal T$ satisfies $\Hom_{\mathcal T}(G,\Sigma^n X)=0$
for all $G\in\mathcal G$ and $n\in\mathbb Z$,
then $X\cong 0$.
Such a set $\mathcal G$ is called a \emph{set of compact generators}.
We allow shifts in the detection condition; equivalently, all shifts
of $\mathcal G$ together form a generating set in the unshifted
convention of the cited definition.

\item[(2)] A full triangulated subcategory $\mathcal S\subseteq\mathcal T$
is \emph{thick} if it is closed under direct summands in $\mathcal T$,
and \emph{localizing} if it is closed under arbitrary set-indexed
coproducts in $\mathcal T$. Every localizing subcategory is thick.

\item[(3)] For a collection $\mathcal G$ of objects of $\mathcal T$,
write $\operatorname{Thick}_{\mathcal T}(\mathcal G)$ and
$\operatorname{Loc}_{\mathcal T}(\mathcal G)$ for the smallest thick and localizing
subcategories of $\mathcal T$ containing $\mathcal G$, respectively.
\end{enumerate}
\end{dfn}
\begin{prp}\label{prop:relative-compacts}
Let $(\X,\Y)$ be an admissible balanced pair of finite dimension
in $\Mod{A}$. Suppose that $\X=\Add(\mathcal X_0)$ for a set
$\mathcal X_0$ of finitely generated $A$-modules. Then
$\mathbf K_{\Q}(\X)$ is compactly generated, that is,
$$\mathbf K_{\Q}(\X)=\mathrm{Loc}_{\mathbf K_{\Q}(\X)}(\mathcal G_{\X})\quad\text{and}\quad \mathbf K_{\Q}(\X)^c
=\Thick_{\mathbf K_{\Q}(\X)}(\mathcal G_{\X}),$$
where $\mathcal G_{\X}
=\{S_q(X)\mid q\in\Q,\ X\in\mathcal X_0\}.$
\end{prp}

\begin{proof}
Since $\X=\Add(\mathcal X_0)$, $\RepQ{\X}$
is closed under coproducts in $\Mod{\Q,A}$.
 We mention that $\RepQ{\X}$ is a Frobenius category and its projective-injective objects form $\Prj(\cB)$ by Proposition \ref{prop:split-frobenius}.
Since $\Prj(\cB)$ is closed under coproducts, it follows that a morphism
$\bigoplus_iP_i\to N$ factors through a projective-injective
object if and only if its restriction to each $P_i$ does.
By Lemma~\ref{lem:stable-identification}, we obtain the natural
isomorphism
\[
\Hom_{\mathbf K_{\Q}(\X)}
\left(\bigoplus_{i\in I}P_i,N\right)
\cong
\prod_{i\in I}\Hom_{\mathbf K_{\Q}(\X)}(P_i,N).
\]
Thus $\mathbf K_{\Q}(\X)$ admits coproducts. Fix $q\in\Q$ and $X\in\mathcal X_0$, and let $(P_i)_{i\in I}$ be a family of objects in $\RepQ{\X}$.
Write $\iota_i\colon P_i\to\bigoplus_{j\in I}P_j$
for the canonical inclusion. Since
$S_q(X)$ is supported at $q$ and $X$ is finitely generated,
the canonical map
\[
\theta\colon
\bigoplus_{i\in I}\Hom_{\Q,A}(S_q(X),P_i)
\xrightarrow{\ \sim\ }
\Hom_{\Q,A}\left(S_q(X),\bigoplus_{i\in I}P_i\right),
\qquad
(f_i)_i\longmapsto\sum_i\iota_i f_i
\]
is an isomorphism.

For $U,V\in\RepQ{\X}$, let $\mathcal I(U,V)$ denote the
subgroup of morphisms factoring through an object of
$\Prj(\cB)$. We show that $\theta$ restricts to an isomorphism
\[
\bigoplus_{i\in I}\mathcal I(S_q(X),P_i)
\xrightarrow{\ \sim\ }
\mathcal I\left(S_q(X),\bigoplus_{i\in I}P_i\right).
\]
Let $(f_i)_i$ belong to $\bigoplus_{i\in I}\mathcal I(S_q(X),P_i)$, and let
$J=\{i\in I\mid f_i\ne0\}$. For each $i\in J$, $f_{i}$ admits a factorization
\[
S_q(X)\xrightarrow{a_i}T_i\xrightarrow{b_i}P_i
\]
with $T_i\in\Prj(\cB).$
Let $\varepsilon_i\colon T_i\to\bigoplus_{j\in J}T_j$ be the
canonical inclusion, and let
$\iota_J\colon\bigoplus_{i\in J}P_i\to\bigoplus_{i\in I}P_i$
be the inclusion of the finite subcoproduct. Since $J$ is finite, these factorizations give a commutative diagram
\[
\xymatrix@C=2.5em@R=2em{
S_q(X)
  \ar[rr]^{\theta((f_i)_i)}
  \ar[dr]_{\sum_{i\in J}\varepsilon_i a_i}
&& \displaystyle\bigoplus_{i\in I}P_i\\
& \displaystyle\bigoplus_{i\in J}T_i
  \ar[ur]_{\iota_J\circ\left(\bigoplus_{i\in J}b_i\right)} &
}
\]
with $\bigoplus_{i\in J}T_i\in\Prj(\cB)$. Thus
$\theta((f_i)_i)$ belongs to $\mathcal I\left(S_q(X),\bigoplus_{i\in I}P_i\right)$.

Conversely, suppose that
$g\colon S_q(X)\to\bigoplus_iP_i$ factors through an object
$T\in\Prj(\cB)$. For each $i\in I$, let
$\pi_i\colon\bigoplus_{j\in I}P_j\longrightarrow P_i$
be the canonical projection onto the $i$-th summand.
Since $g$ factors through $T$, so does $\pi_i g$, and hence
$\pi_i g\in\mathcal I(S_q(X),P_i)$. Moreover, only finitely
many $\pi_i g$ are nonzero, because $S_q(X)$ has finite support
and finitely generated values. Therefore
$\theta^{-1}(g)=(\pi_i g)_{i\in I}
\in\bigoplus_{i\in I}\mathcal I(S_q(X),P_i).$
Passing to the quotients by $\mathcal I$ and using
Lemma~\ref{lem:stable-identification}, we obtain an isomorphism
\[
\bigoplus_{i\in I}
\Hom_{\mathbf K_{\Q}(\X)}(S_q(X),P_i)
\cong
\Hom_{\mathbf K_{\Q}(\X)}
\left(S_q(X),\bigoplus_{i\in I}P_i\right).
\]
Hence $S_q(X)$ is compact in $\mathbf K_{\Q}(\X)$.

It remains to show that $\mathcal G_{\X}$ generates
$\mathbf K_{\Q}(\X)$. Let $P\in\RepQ{\X}$ satisfy
\[
\Hom_{\mathbf K_{\Q}(\X)}(S_q(X),\Sigma^mP)=0
\]
for $q\in \Q$, $X\in\mathcal X_0$ and $m\in\Z.$
Since $\X=\Add(\mathcal X_0)$ and $S_q$ preserves coproducts
and direct summands, the vanishing for $m=1$ extends to all
$X\in\X$. By Proposition \ref{prop:finite-model} and \cite[Theorem 8.18]{Gillespie24}, we have an isomorphism
\[
\Ext^1_{\QFex}(S_q(X),P)
\cong\Hom_{\mathbf K_{\Q}(\X)}(S_q(X),\Sigma P)=0
\]
for $q\in\Q$ and $X\in\X.$
It follows from  Theorem~\ref{thm:stalk} and Proposition~\ref{prop:finite-model} that
\[
P\in\RepQ{\X}\cap\W(\X)
=\GPrj(\cB)\cap\W
=\Prj(\cB).
\]
Hence $P\cong0$ in $\mathbf K_{\Q}(\X)$, so
$\mathcal G_{\X}$ is a set of compact generators.
The description of compact objects follows from
\cite[Lemma~2.2]{Neeman92}.
\end{proof}

Assume that $A$ is left-Gorenstein. By
Proposition~\ref{prop:localization-compatible}, the equivalence
$\Phi_0\colon\KP\to\KI$ identifies the localization functors
$Q_P$ and $Q_I$ up to natural isomorphism. The recollement of
$\KI$ in \cite[Theorem~3.20]{MY} therefore induces a recollement
of $\KP$.

\begin{cor}\label{cor:projective-recollement}\label{cor:projective-compacts}
Let $A$ be a left-Gorenstein ring. The following statements hold.
\begin{prt}
\item The inclusion $i_{P*}\colon\KAP\hookrightarrow\KP$ and
$Q_P\colon\KP\to\DQ$ extend to a recollement
\[
\xymatrix@C=3.5em{
\KAP
  \ar[r]|{i_{P*}}
&
\KP
  \ar@<-1.6ex>[l]_{i_P^*}
  \ar@<1.6ex>[l]^{i_P^!}
  \ar[r]|{Q_P}
&
\DQ
  \ar@<-1.6ex>[l]_{L_P}
  \ar@<1.6ex>[l]^{R_P}
}.
\]
In particular, $Q_P$ induces a triangle equivalence
\[
\KP/\KAP\xrightarrow{\ \sim\ }\DQ.
\]

\item If $A$ is also left noetherian, then $\KP$ and $\KAP$
are compactly generated.
\end{prt}
\end{cor}

\begin{proof}
\textup{(a)} By Proposition~\ref{prop:localization-compatible}, we have
the following commutative diagram  up to natural isomorphism:
\[
\begin{CD}
\KAP @>{i_{P*}}>> \KP @>{Q_P}>> \DQ\\
@V{\Phi_{\mathrm{ac}}}V{\sim}V @V{\Phi_0}V{\sim}V @|\\
\KAI @>{i_{I*}}>> \KI @>{Q_I}>> \DQ.
\end{CD}
\]
By \cite[Theorem~3.20]{MY}, the lower row extends to a
recollement with adjoint triples $(i_I^*,i_{I*},i_I^!)$ and
$(L_I,Q_I,R_I)$. Choose quasi-inverses of $\Phi_0$ and
$\Phi_{\mathrm{ac}}$. Transporting the adjoints along the
vertical equivalences gives
$$
i_P^*=\Phi_{\mathrm{ac}}^{-1}i_I^*\Phi_0,
\quad i_P^!=\Phi_{\mathrm{ac}}^{-1}i_I^!\Phi_0,\quad
L_P=\Phi_0^{-1}L_I,\quad
 R_P=\Phi_0^{-1}R_I.
$$
These functors extend the upper row to a recollement.
Thus $Q_P$ induces the triangle equivalence
\[
\KP/\KAP\xrightarrow{\ \sim\ }\DQ.
\]

\textup{(b)} Assume in addition that $A$ is left noetherian.
By \cite[Theorems~4.8 and~4.9]{MY}, $\KI$ and $\KAI$
are compactly generated. The triangle equivalences
$\Phi_0$ and $\Phi_{\mathrm{ac}}$ therefore imply that
$\KP$ and $\KAP$ are compactly generated.
\end{proof}


\begin{thebibliography}{99}
\bibitem{AS80}
M.~Auslander and S.~O.~Smal{\o},
\emph{Preprojective modules over Artin algebras},
J.~Algebra \textbf{66} (1980), 61--122.

\bibitem{Be}
A.~Beligiannis,
\emph{The homological theory of contravariantly finite subcategories:
Auslander--Buchweitz contexts, Gorenstein categories and (co)stabilization},
Comm. Algebra \textbf{28} (2000), 4547--4596.

\bibitem{Buhler}
T.~B\"uhler, Exact categories, Expo. Math. 28 (2010), 1--69.

\bibitem{Chen}
X.-W.~Chen,
\emph{Homotopy equivalences induced by balanced pairs},
J. Algebra \textbf{324} (2010), no.~10, 2718--2731.

\bibitem{DLLM26}
Z.~Di, L.~Li, L.~Liang and Y.~Ma,
\emph{Flat model structures and Gorenstein objects in functor categories},
Proc. Roy. Soc. Edinburgh Sect. A \textbf{156} (2026), no.~2, 343--363.

\bibitem{Gillespie}
J.~Gillespie,
\emph{Model structures on exact categories},
J. Pure Appl. Algebra \textbf{215} (2011), no.~12, 2892--2902.

\bibitem{Gillespie24}
J.~Gillespie,
\emph{Abelian model category theory},
Cambridge University Press, 2024.

\bibitem{GS}
F.~Genovese and C.~Sava, with an appendix by J.~\v{S}\v{t}ov\'{\i}\v{c}ek,
\emph{The derivator of a pretriangulated dg-category},
J. Pure Appl. Algebra \textbf{230} (2026), no.~11, 108417.

\bibitem{Happel}
D.~Happel,
\emph{Triangulated categories in the representation theory of
finite-dimensional algebras},
London Math. Soc. Lecture Note Ser., vol.~119,
Cambridge University Press, Cambridge, 1988.

\bibitem{HJ22}
H. Holm and P. J{\o}rgensen, \emph{The $Q$-shaped derived category
of a ring}, J. Lond. Math. Soc. (2) \textbf{106} (2022), no.~4,
3263--3316.

\bibitem{HJ24}
H. Holm and P. J{\o}rgensen, \emph{The $Q$-shaped derived category
of a ring---compact and perfect objects}, Trans. Amer. Math. Soc.
\textbf{377} (2024), no.~5, 3095--3128.

\bibitem{HJ26}
H.~Holm and P.~J{\o}rgensen,
\emph{Acyclic and totally acyclic objects in the $Q$-shaped
derived category},
preprint (2026),
\href{https://arxiv.org/abs/2608.27660}{arXiv:2608.27660}.

\bibitem{HRYY}
J.~Hu, W.~Ren, X.~Yang, and H.~You,
\emph{Quillen equivalences for chain homotopy categories induced by
balanced pairs},
Sci. China Math. (2026), \href{https://doi.org/10.1007/s11425-025-2624-7}
{doi:10.1007/s11425-025-2624-7}.


\bibitem{MY}
Y.~Ma and P.~Yang,
\emph{A Krause-type recollement for $Q$-shaped derived categories},
preprint (2026),
\href{https://arxiv.org/abs/2610.21507v1}{arXiv:2610.21507v1}.

\bibitem{Neeman92}
A. Neeman, \emph{The connection between the $K$-theory localization
theorem of Thomason, Trobaugh and Yao and the smashing subcategories
of Bousfield and Ravenel}, Ann. Sci. \'Ecole Norm. Sup. (4)
\textbf{25} (1992), no.~5, 547--566.

\bibitem{SV26}
A. Slaftsos and J. Vit\'{o}ria, \emph{Relative $Q$-shaped homological
algebra}, preprint (2026),
\href{https://arxiv.org/abs/2602.22986}{arXiv:2602.22986}.

\bibitem{WLH}
J.~Wang, H.~Li, and Z.~Huang,
\emph{Applications of exact structures in abelian categories},
Publ. Math. Debrecen \textbf{88} (2016), no.~3--4, 269--286.

\end{thebibliography}
\end{document}